\documentclass[11pt]{article}
\usepackage{xcolor}
\usepackage[english]{babel}
\usepackage[utf8]{inputenc}
\usepackage[T1]{fontenc}
\usepackage{amsmath,amsfonts,amssymb,amsthm,mathtools,latexsym}
\usepackage{graphicx,float}
\usepackage{booktabs,tabularx,array}
\usepackage{titlesec}
\usepackage[colorlinks=true,linkcolor=black,citecolor=blue,urlcolor=blue]{hyperref}
\titleformat{\paragraph}
{\normalfont\bfseries} %
{\theparagraph} %
{1em} %
{} %
\titlespacing*{\paragraph}{0pt}{3pt}{1em} %

\newcommand{\R}{\mathbb{R}}

\newcommand{\E}{\mathbb{E}}

\colorlet{rev}{blue}
\long\def\blue#1{{\color{rev}#1}}

\def\Zc{{\cal Z}}

\def\Tc{{\cal T}}

\def\eps{\varepsilon}
\def\taub{\bar \tau}
\def\omb{\bar \omega}

\def\Omb{\overline \Omega}

\def\Fbb {\overline{\mathbb{F}}}
\def\Fcb{\overline{\mathcal{F}}}
\def\Pbb{\overline{\mathbb{P}}}
\def\Lcb{\overline{\mathcal{L}}}
\def\Ycb{\overline{\mathcal{Y}}}

\def\V{\mathbb{V}}

\def\Lb{\overline L}

\def\Pb{\overline P}
\def\Rb{\overline R}
\def\Sb{\overline S}
\def\Wb{\overline W}

\def\Yb{\overline Y}

\def\fb{\bar f}

\allowdisplaybreaks
\usepackage[left= 3cm]{geometry}
\newtheorem{remark}{Remark}
\newtheorem{theorem}{Theorem}[section]
\newtheorem{assumption}{Assumption}[section]

\newtheorem{lemma}[theorem]{Lemma}
\newtheorem{proposition}[theorem]{Proposition}
\theoremstyle{definition}
\newtheorem{definition}{Definition}[section]

\def\1{\mathbf{1}}
\def\x{\times}

\def\F{\mathbb{F}}

\title{
Optimal subsidy schemes for
  renewable energy: Stackelberg mean-field game of timing with heterogeneous producers 
}

\author{Roxana Dumitrescu \footnote{ENSAE Paris, CREST, Institut Polytechnique de Paris, Palaiseau, France. Email: \texttt{roxana.dumitrescu@ensae.fr}}
\and Xiangying Pang \footnote{The Chinese University of Hong Kong, Department of Mathematics. Email:\texttt{xypang@math.cuhk.edu.hk}}
\and Xiaolu Tan \footnote{The Chinese University of Hong Kong, Department of Mathematics, research supported by Hong Kong RGC General Research Fund (project 14302622) and the Faculty Direct Grant. Emai: \texttt{xiaolu.tan@cuhk.edu.hk}}
\and Peter Tankov \footnote{ENSAE Paris, CREST, Institut Polytechnique de Paris, Palaiseau, France. Email: \texttt{peter.tankov@ensae.fr}}
}

\begin{document}

\date{\today}

\maketitle

\vspace{-0.5cm}

\begin{abstract}
	
We study optimal subsidy schemes for renewable energy deployment, extending the model of A\"id, Dumitrescu and Tankov \cite{AidDT} to allow for the presence of a regulator and of heterogeneous agents. The regulator interacts with a mean field of potential renewable producers belonging to a continuum of heterogeneous classes, who optimize their time of market entry.
The reward function of each producer depends on the subsidy and the market electricity price, jointly determined by all producers present in the market through the merit-order mechanism.
Building on this equilibrium analysis, we study the optimal subsidy scheme aiming to find a tradeoff between the subsidy cost and the social (climate) cost of the conventional electricity production and identify a \emph{universal} scheme which accounts for randomness of the production yet does not depend on the individual characteristics of the producers, which may not be observed by the regulator. From a mathematical standpoint, we formulate the regulator's problem as a \textit{Stackelberg mean-field game of timing with heterogeneous agents}, a class of problems that has received relatively little attention in the literature. We establish the existence of a strong equilibrium for any admissible subsidy scheme and show that, despite the endogenous feedback through electricity prices, the regulator's problem can be reduced to an ordered multiple optimal stopping problem.

In a numerical illustration calibrated to the UK electricity market, the optimal subsidy reduces the total social cost by about $38\%$ relative to the equilibrium without subsidies, and a simple subsidy that declines linearly in time achieves almost the same reduction. 
\end{abstract}

\section{Introduction}

The electricity sector is one of the hot spots of climate transition:
to meet the net zero targets it is necessary to both decarbonize the
existing electricity production and deploy new low carbon energy
sources required to electrify transport, industry and other
carbon-emitting sectors \cite{IPCCAR6Synthesis2023,
  IEANetZero,IEARenewables2024,IRENACosts2023}. While wind and solar
energy has now achieved grid parity in many countries following substantial cost reductions, regulatory subsidies may still be necessary to achieve large scale deployment \cite{Borenstein2012,Newbery2016}. Regulatory interventions are also needed to ensure that the green transition of the energy sector proceeds in an orderly manner, avoiding price spikes and supply shortages due to the intermittency of renewable energy production.

Mean-field games (MFG) provide a mathematical framework for analyzing strategic interactions within large populations of agents, where each individual responds to the aggregate behavior of the population while having a negligible influence on it \cite{CarmonaDelarue2018, HuangCainesMalhame2007,LasryLions2007}. Because of the decentralized nature of renewable energy production with many small producers interacting with one another through the electricity price, MFG have been used by several authors for analyzing renewable energy deployment and other problems related to energy transition \cite{AidDT,campi2026mean,carmona2022carbon,DLT2023,shrivats2022mean}.

The question of regulation in the presence of a large population of agents has  been addressed in the MFG literature, both with application to the regulation of electricity markets and in a more general setting. Two key approaches are principal-agent MFG, where the regulator plays the role of a principal contracting with a mean-field of agents \cite{alasseur2026rank,carmona2021finite,mastrolia2025agency,elie2021meanfield,elie2019tale}, and MFG with a major player with Stackelberg interactions \cite{aurell2022optimal,bichuch2025green,carmona2022carbon,carmona2016probabilistic,dayanikli2024multipopulation,sanjari2025incentive}, where the regulator plays the role of a leader, which commits to a strategy, and one looks for a Nash equilibrium among the agents given the strategy of the regulator. 

\begin{figure}
  \centerline{\includegraphics[width=0.9\textwidth]{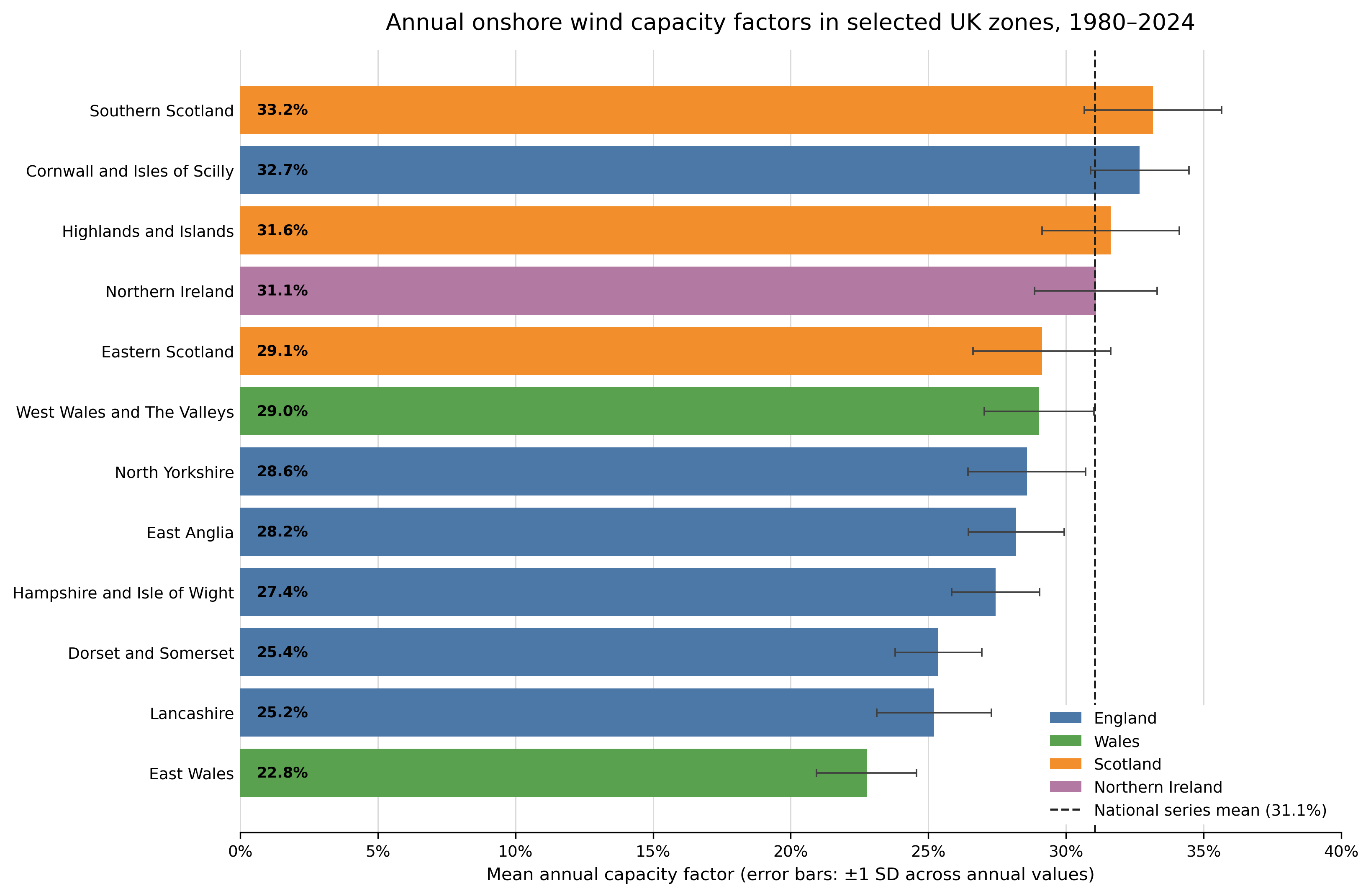}}
\caption{Average annual capacity factors of wind power plants in
  selected UK regions. The averages are computed using simulated
  production from 1980 to 2024 assuming the current fleet.
  Calculations are based on synthetic onshore wind data from Renewables.ninja \protect\cite{RenewablesNinja,StaffellPfenninger2016}.}
\label{capacity_factors.fig} 
\end{figure}

Here we follow \cite{AidDT} in modeling the potential renewable
producers, looking for the optimal moment to enter the market, with stochastic dynamically evolving capacity factors, as a
mean-field of agents aiming to choose the optimal stopping time,
leading to a MFG of timing (optimal stopping).
This class of MFG problems has been less explored
  in the literature than MFG with regular control, but  several
  approaches have been developed in the recent years, see \
  \cite{carmona2017mean, nutz2018mean, bertucci2018optimal,
    bouveret2020mean, DLTLP2021, DLT2023, possamai2025mean,
    ferrari2026existence, HeTanZou, cosso2026new}.
Unlike \cite{AidDT} however, our model accounts
  for the presence of a regulator and agent heterogeneity. Indeed,
the average capacity factor of a wind plant exhibits significant
variations depending on the geographical location of the plant, see
Figure \ref{capacity_factors.fig} for a UK illustration. In our model
we therefore first extend the framework of
\cite{AidDT} by considering {a continuum of} classes of agents with
different average capacity factors, described by an atomless
distribution of types $\gamma(d\ell)$; in the numerical experiments, this continuum is approximated by finitely many representative types.

Furthermore, we consider a regulator who allocates a subsidy to each renewable producer at the time when they enter the market and start generating electricity.
The regulator aims to minimize the sum of the social cost of conventional electricity production, interpreted as a carbon externality cost and the cost of subsidy payments. 
The regulator knows the distribution $\gamma$ of producer types and
the profile of average capacity factors $\ell\mapsto\theta^\ell$, but does not know which type each producer belongs to. 
We look for a subsidy which is universal, in the sense that it may
depend on the idiosyncratic randomness of each producer, but not on
the parameters specific to each producer.  From a mathematical standpoint, our problem can be formulated as a \textit{Stackelberg mean-field game of timing with heterogeneous agents}. While both mean-field games of optimal stopping  and Stackelberg mean-field games with regular controls have received considerable attention, the literature on incentive design in mean-field games of optimal stopping remains comparatively limited. Related developments include major--minor mean-field games of stopping \cite{yu2026major}  in discrete time and two-player Stackelberg stopping games \cite{zhang2025stackelberg}.

More precisely, given a fixed subsidy process, one obtains a MFG of timing with heterogeneous agents.
To obtain the existence of the equilibrium solution, we adopt the approach in \cite{HeTanZou} which is suitable for MFG with heterogeneous agents.
Since the capacity factor of each (heterogeneous) agent is driven by an independent Brownian motion, we reformulate it equivalently into a setting with the same Brownian motion by aggregation techniques.
This allows us to obtain the existence of the strong equilibrium solution in the sense that every agent uses a strong stopping time.
Notice that the existence results of MFG of timing in \cite{HeTanZou}
are obtained only for $\varepsilon$-equilibrium solution.
Furthermore, the specific structure of our model, in particular the heterogeneity of agents, makes a direct application of the results in \cite{HeTanZou} more delicate. We therefore develop a tailored existence proof to address these specific challenges.
Then, following a similar approach as in \cite{AidDT}, we also establish the uniqueness of the corresponding equilibrium electricity price.
Next, by using the mean-field version of the Bank-El Karoui representation theorem \cite{BankElKaroui,HeTanZou}, we establish the equivalence between the  optimal subsidy problem and an ordered multiple optimal stopping problem. In this formulation, the regulator computes the optimal stopping time for each class of agents to minimize the combined objective of reducing the social cost of carbon emissions and the economic cost of subsidies, and then a universal subsidy is constructed which achieves exactly the optimal stopping time for each class. A distinctive feature of our framework is
that the producers’ entry decisions jointly determine the electricity price, which in turn affects their individual
incentives to enter the market. Despite this endogenous feedback, we reduce the regulator's problem to a single-level optimization problem over ordered stopping times by incorporating the Nash equilibrium conditions into the explicit constructionof the universal subsidy scheme.
Finally, we solve a discretization of the ordered stopping problem numerically and illustrate the resulting subsidy on a UK calibration.

In our numerical example, the computed subsidy reduces the total
social cost by $37.90\%$ relative to the equilibrium without
subsidies. 
A simple subsidy that declines linearly to zero achieves a $37.41\%$ reduction when we select its initial payment by numerical search.

The paper is organized as follows. Section \ref{sec:MFG} introduces the
electricity-market mean-field game and proves the equilibrium results. Section
\ref{sec:subsidy} formulates the optimal subsidy scheme problem and gives the ordered stopping
reformulation. Section \ref{sec:numerics} describes the numerical algorithm, presents the
numerical experiment, and discusses the effect of the subsidy policies we construct.
Appendix \ref{app:LLN} provides a law of large numbers justifying the interaction term.

\section{A Mean-Field Game of timing for electricity market}
\label{sec:MFG}
In this section, we introduce a mean-field game (MFG) model of timing inspired by A\"id, Dumitrescu and Tankov \cite{AidDT},
	where there is \textit{one conventional producer} (who stays in the market), 
	together with \textit{a continuum family of heterogeneous renewable producers} indexed by $\ell \in [0,1]$ who are interacting through the electricity price and who have to decide the optimal moment to enter the market.

\subsection{Probabilistic setting and renewable producers' entry time  problem}

	To formulate the problem, we consider a complete probability space $(\Omega, \mathcal{F}, \mathbb{P})$,
	equipped with a family of Brownian motions $\{(W^{\ell}_t)_{t \geq 0}, ~ \ell \in [0,1] \}$, which are mutually independent.
	Let $T> 0$ be the given time horizon.
	For each $\ell \in [0,1]$, let us denote by $\F^{\ell}$ the filtration generated by the Brownian motion $W^{\ell}$,
	and by $\Tc^{\ell}$ the collection of all $\F^{\ell}$-stopping times taking values in $[0,T]$.
    
	We assume that all renewable producers have the same maximum potential production capacity $M > 0$, while the
	capacity factors $S^{\ell}_t$ are heterogeneous depending on the type of producer $\ell$. The processes  $S^{\ell}_t$, for $\ell \in [0,1]$ follow the following Jacobi dynamics:
	\begin{align} \label{eq:def_Sl}
		dS_t^{\ell}
		~=~
		\kappa \big(\theta^{\ell} - S_t^{\ell} \big)dt
		~+~
		\delta \sqrt{S_t^{\ell} (1-S_t^{\ell})} dW_t^{\ell},
	\end{align}
	with initial condition $S^{\ell}_0 = s_0$.
	In the above, $s_0 \in (0,1)$, $\kappa > 0$, $\delta > 0$ and $\theta^{\ell} \in (0,1)$ are fixed constants.
	The distribution of the types of agents is given by $\gamma(d \ell)$ on $([0,1],\mathcal{B}([0,1]))$,
	which is assumed to have no atom.

	\vspace{0.5em}

	Each renewable producer chooses an optimal stopping time $\tau_{\ell} \in \Tc^{\ell}$ to enter the electricity market.
	The producer pays an initial installation fee and then receives a profit during the period $[\tau_{\ell}, T]$ which depends on the production $M S^{\ell}_t$ and the electricity price $P_t$.
	Moreover, at the entry time $\tau_{\ell}$, the renewable producer receives a subsidy with amount $Y^{\ell}_{\tau_{\ell}}$ from the regulator.
	The subsidy process $Y^{\ell} = (Y^{\ell}_t)_{t \in [0,T]}$ is assumed to be $\F^{\ell}$-optional, upper semicontinuous in expectation (USCE) and of class (D).
	Given a price $(P_t)$, the producer $\ell$ solves the following optimal stopping problem:
	\begin{align}\label{eq:optstop}
		\max_{\tau_{\ell} \in \Tc^{\ell}} 
		\E \Big[ \int_0^{\tau_{\ell}} f^{\ell}(t,\cdot, P_t) dt 
			+
		 Y^{\ell}_{\tau_{\ell}}
		\Big],
	\end{align}
	where 
	$$
		f^{\ell}(t,\omega,p):=e^{-\rho t}(-Mp S_t^{\ell}(\omega)+C_t),
		~~\mbox{for all}~
		(t,\omega,p) \in [0,T] \x \Omega \x \R_+,
	$$
	and
	\[
		C_t:=k_R+\rho K_R+\gamma_R K_R e^{-(\rho+\gamma_R)(T-t)},
		\qquad t\in[0,T].
	\]
Here, \(\rho>0\) is the discount rate, \(K_R\) represents the fixed investment cost, \(k_R\) is the running cost,
	and \(\gamma_R\) is the depreciation rate; following \cite{AidDT}, the investment cost is expressed through the equivalent flow cost \(C_t\).
	Since $f^{\ell}(t,\omega,P_t)=-e^{-\rho t}(MP_tS^{\ell}_t-C_t)$, the expected discounted operating profit after entry,
	$\E\big[\int_{\tau_\ell}^T e^{-\rho t}(MP_tS^{\ell}_t-C_t)\,dt\big]$, differs from
	$\E\big[\int_0^{\tau_\ell} f^{\ell}(t,\cdot,P_t)\,dt\big]$ only by the quantity
	$\E\big[\int_0^T e^{-\rho t}(MP_tS^{\ell}_t-C_t)\,dt\big]$, which does not depend on $\tau_\ell$.
	Hence \eqref{eq:optstop} is equivalent to maximizing the expected discounted profit after entry plus the subsidy.
	
\subsection{The mean-field game and equilibrium electricity price}

	Assume that the total demand of the electricity market is
        given by $D_t$ at time $t \in [0,T]$, where $D$ is a
        deterministic function with bounded variation on $[0,T]$.
	Moreover, following \cite{AidDT}, we assume that the renewable producers have the priority to sell the electricity to the market,
	so that the residual demand is supplied by the conventional producer, 
	and hence the market electricity price $P_t$ is given as the marginal cost of the conventional producer:
	\begin{equation} \label{eq:electricity_Pt}
		P_t 
		~=~
		\inf \big\{ p \in \R_+ ~: (D_t - R_t)_+ \le F_0(p) \big\} \wedge \overline P,
	\end{equation}
    with 
	\begin{align} \label{eq:total_supply}
		R_t:=~
		M \int_{0}^{1} \E\big[ S^{\ell}_t \1_{\{ t \ge \hat \tau_{\ell} \}} \big] ~\gamma(d \ell) .
	\end{align}

	In the above expression, $F_0 : \R_+ \rightarrow \R_+$ is the supply function of the conventional producer (given the electricity price), and the constant $\overline P$ is the electricity price cap in the market.
	
	\vspace{0.5em}
	
	Notice that $(D_t)_{t \in [0,T]}$, $F_0: \R_+ \rightarrow \R_+$ and $\overline P$ are all fixed.
	Then the market price process $(P_t)_{t \in [0,T]}$ depends on the total supply of the renewable electricity $(R_t)_{t \in [0,T]}$,
	 which in turn depends on the distribution of $(S^{\ell}_{\cdot}, \hat \tau_{\ell})_{\ell \in [0,1]}$ as given in \eqref{eq:total_supply},
	and the optimal stopping times $\hat \tau_{\ell}$ depend on the market price $(P_t)_{t \in [0,T]}$. 
	We therefore obtain a mean-field game of timing, whose solution is a Nash equilibrium.

	\begin{definition} \label{def:MFG_solution}
		A solution to the above MFG of timing in the electricity market is a family $(\hat \tau_{\ell})_{\ell \in [0,1]}$, 
		such that, for each $\ell \in [0,1]$, $\hat \tau_{\ell}$ is a $\F^{\ell}$-stopping time in $\Tc^{\ell}$ solving the optimal stopping time problem \eqref{eq:optstop},
		with the corresponding electricity price $P_t$ given by \eqref{eq:electricity_Pt} and the renewable electricity supply given by \eqref{eq:total_supply}.
	\end{definition}

	\begin{remark} \label{rem:interaction}
		Classical MFG are usually formulated with homogeneous agents, 
		and the interaction term is obtained as limit of finite population average when the population number increases by using the law of large numbers.
		Here we consider a family of heterogeneous producers, and we provide an analogue of law of large numbers results in Proposition \ref{prop:LLN} to justify it.
	\end{remark}

	In the following, we will study the well-posedness of the MFG for each given subsidy process $(Y^{\ell})_{\ell \in [0,1]}$ and then study the optimal subsidy problem.
	Let us assume the following conditions.
	
	\begin{assumption} \label{assum:wellposedness}
		$\mathrm{(i)}$ The map $F_0: \R_+ \rightarrow \R_+$ is continuous and strictly increasing, with $F_0(0)=0$, and that $F_0^{-1}$ is Lipschitz on compact subsets of $\R_+$.

		\vspace{0.5em}
	
		\noindent $\mathrm{(ii)}$ The map $\ell \longmapsto \theta^{\ell}$ is continuous and strictly decreasing, and $2 \kappa \theta^{1} \ge \delta^2$ and $2\kappa(1-\theta^0)\ge \delta^2$.

		\vspace{0.5em}

		\noindent $\mathrm{(iii)}$ The demand satisfies
		$$
			D_t ~>~ \Rb := M \max\{ s_0, \bar\theta \},
			~~\mbox{for all}~ t \in [0,T],
			~~\mbox{where}~
			\bar\theta := \theta^0 = \sup_{\ell \in [0,1]} \theta^\ell.
		$$
	\end{assumption}

	\begin{remark} \label{rem:positive_price}
		Since $S^\ell_t \ge 0$ and $\E[S^\ell_t] = \theta^\ell + (s_0 - \theta^\ell) e^{-\kappa t} \le \max\{s_0, \bar\theta\}$,
		any aggregate renewable supply of the form \eqref{eq:total_supply} satisfies $0 \le R_t \le \Rb$.
		Under Assumption \ref{assum:wellposedness}.(iii), the residual demand $(D_t - R_t)_+ \ge D_t - \Rb$ is therefore strictly positive,
		and, since $F_0$ is continuous and strictly increasing with $F_0(0) = 0$, the electricity price is strictly positive:
		$$
			P_t ~=~ F_0^{-1}\big( (D_t - R_t)_+ \wedge F_0(\Pb) \big) ~>~ 0,
			\qquad t \in [0,T].
		$$
		The same holds for the price $P^R$ associated with any deterministic path $R$ with values in $[0, \Rb]$, see \eqref{eq:def_fb} below.
	\end{remark}

\subsection{Existence of an equilibrium}

	Let us denote by $\Omb$ the canonical space of all $\R$-valued continuous paths on $[0,T]$, equipped with the canonical process $\Wb = (\Wb_t)_{0 \le t \le T}$
	and the canonical filtration $\Fbb = (\Fcb_t)_{0 \le t \le T}$.
	Let $\Pbb$ denote the Wiener measure under which $\Wb$ is a standard Brownian motion.
	We now define the family of stochastic capacity factor $\Sb^\ell = (\Sb^\ell_t)_{t \in [0,T]}, \ell \in [0,1]$ on the canonical space, which is given by $\Sb^{\ell}_0 = s_0$ and
		\begin{align} \label{eq:def_Sb}
		d \Sb^\ell_t
		~=~
		\kappa \big(\theta^\ell - \Sb^\ell_t \big)dt
		~+~
		\delta \sqrt{\Sb^\ell_t (1-\Sb^\ell_t)} d \Wb_t,
		~~\Pbb \mbox{-a.s.}
	\end{align}

	\begin{lemma}\label{lemm:increasing}
		Let Assumption \ref{assum:wellposedness}.$\mathrm{(ii)}$ hold true.
		Then there exists a family of $\Fbb$-adapted continuous processes $(\Sb^{\ell})_{\ell \in [0,1]}$ such that:
		for each $t > 0$, $\ell \longmapsto \Sb^{\ell}_t$ is strictly decreasing almost surely;
		and for each $\ell \in [0,1]$, $\Sb^{\ell}$ is a strong solution to  
		\begin{align} \label{eq:def_Sb_monotone}
			d \Sb^{\ell}_t
			~=~
			\kappa \big(\theta^{\ell} - \Sb^{\ell}_t \big)dt
			~+~
			\delta \sqrt{\Sb^{\ell}_t (1-\Sb^{\ell}_t)} d \Wb_t,
			~~\Pbb \mbox{-a.s.}
		\end{align}
		Moreover, $(\ell, t) \longmapsto \Sb^{\ell}_t$ is continuous on $[0,1] \x [0,T]$ almost surely.
	\end{lemma}
	\begin{proof}
	
		\textit{Step 1 (reparametrization)}.
		Let $\Theta := [\theta^1, \theta^0]$. By Assumption \ref{assum:wellposedness}.(ii), $\ell \longmapsto \theta^\ell$ is a decreasing homeomorphism from $[0,1]$ onto $\Theta$.
		It is therefore enough to construct a family $(\Sb^{(\vartheta)})_{\vartheta \in \Theta}$ of continuous adapted processes such that
		$\Sb^{(\vartheta)}$ solves \eqref{eq:def_Sb_monotone} with $\theta^\ell$ replaced by $\vartheta$,
		$(\vartheta, t) \longmapsto \Sb^{(\vartheta)}_t$ is continuous a.s., and $\vartheta \longmapsto \Sb^{(\vartheta)}_t$ is strictly increasing a.s.\ for each $t > 0$;
		one then sets $\Sb^\ell := \Sb^{(\theta^\ell)}$.
		The advantage of the parameter $\vartheta$ is that it enters the drift linearly.

		\vspace{0.5em}

		\noindent \textit{Step 2 (Lipschitz approximation)}.
		For each $\eps > 0$, let $\sigma_{\eps}: [0, 1] \longrightarrow [0,1]$ be a Lipschitz function such that 
		$$
			\sigma_{\eps} (0) = 0, 
			~~~
			\sigma_{\eps}(1) = 0,
			~~~
			\sigma_{\eps}(s) = \delta \sqrt{s(1-s)}, ~~\mbox{for all}~ s \in [\eps, 1- \eps],
		$$
		and let $\Sb^{\eps,(\vartheta)}$ be the unique strong solution of
		\begin{align} \label{eq:def_Sb_eps}
			d \Sb^{\eps,(\vartheta)}_t
			~=~
			\kappa \big(\vartheta - \Sb^{\eps,(\vartheta)}_t \big)dt
			~+~
			\sigma_{\eps}(\Sb^{\eps,(\vartheta)}_t) d \Wb_t,
			~~\Sb^{\eps,(\vartheta)}_0 = s_0.
		\end{align}
		By standard estimates for SDEs with Lipschitz coefficients, for every $p \ge 2$ there is $C_p > 0$ such that
		$\E^{\Pbb}\big[ \sup_{t \le T} |\Sb^{\eps,(\vartheta)}_t - \Sb^{\eps,(\vartheta')}_t|^p \big] \le C_p |\vartheta - \vartheta'|^p$.
		By Kolmogorov's continuity theorem, we may choose a version such that $(\vartheta, t) \longmapsto \Sb^{\eps,(\vartheta)}_t$ is continuous a.s.

		We now prove strict monotonicity. Let $\vartheta < \vartheta'$ and $\Delta := \Sb^{\eps,(\vartheta')} - \Sb^{\eps,(\vartheta)}$.
		Setting $\beta_t := \big(\sigma_\eps(\Sb^{\eps,(\vartheta')}_t) - \sigma_\eps(\Sb^{\eps,(\vartheta)}_t)\big)/\Delta_t$ if $\Delta_t \neq 0$ and $\beta_t := 0$ otherwise,
		$\beta$ is bounded (by the Lipschitz constant of $\sigma_\eps$) and
		$$
			d \Delta_t = \big( \kappa(\vartheta' - \vartheta) - \kappa \Delta_t \big) dt + \beta_t \Delta_t \, d\Wb_t,
			\qquad \Delta_0 = 0.
		$$
		By the variation of constants formula for linear SDEs,
		$$
			\Delta_t = \kappa (\vartheta' - \vartheta)\, \Gamma_t \int_0^t \Gamma_s^{-1} ds,
			\qquad
			\Gamma_t := \exp\Big( -\kappa t - \frac12 \int_0^t \beta_s^2 ds + \int_0^t \beta_s d\Wb_s \Big) > 0,
		$$
		so that $\Delta_t > 0$ for all $t > 0$, a.s.
		Applying this to all pairs of rational numbers $\vartheta < \vartheta'$ in $\Theta$ and using the continuity in $\vartheta$,
		we obtain that, a.s., $\vartheta \longmapsto \Sb^{\eps,(\vartheta)}_t$ is non-decreasing for all $t$;
		if $\Sb^{\eps,(\vartheta_1)}_t = \Sb^{\eps,(\vartheta_2)}_t$ for some $t > 0$ and $\vartheta_1 < \vartheta_2$,
		then monotonicity would force equality for all rational pairs in $(\vartheta_1, \vartheta_2)$, which is a null event.
		Hence $\vartheta \longmapsto \Sb^{\eps,(\vartheta)}_t$ is strictly increasing for all $t > 0$, a.s.

		\vspace{0.5em}

		\noindent \textit{Step 3 (removing the truncation).}
		Let
		$$
			\tau_{\eps} ~:=~ \inf \Big\{ t > 0~: \Sb^{\eps, (\theta^1)}_t \le \eps ~\mbox{or}~ \Sb^{\eps,(\theta^0)}_t \ge 1 - \eps \Big \}.
		$$
		By monotonicity in $\vartheta$, all processes $\Sb^{\eps,(\vartheta)}$, $\vartheta \in \Theta$, stay in $[\eps, 1-\eps]$ on $[0,\tau_\eps]$,
		so that they solve the Jacobi SDE on $[0, \tau_{\eps}]$.
		Under Assumption \ref{assum:wellposedness}.$\mathrm{(ii)}$, the boundaries $0$ and $1$ are not attained by the Jacobi processes with parameters $\theta^1$ and $\theta^0$,
		so that $\tau_{\eps} \to \infty$ a.s.\ as $\eps \searrow 0$ (see e.g. Proposition 1 of \cite{larsson2025stochastic}).
		Take $\eps_n \searrow 0$, set $\tau_n:=\tau_{\eps_n}$ for $n\ge1$, $\tau_0:=0$, and define
		$$
			\Sb^{(\vartheta)}_t := \sum_{n \ge 1} \Sb^{\eps_n, (\vartheta)}_t \1_{\{ t \in [\tau_{n-1}, \tau_n)\}},
			~~\mbox{for all}~
			\vartheta \in \Theta, ~t \in [0,T].
		$$
		By pathwise uniqueness for the Jacobi SDE, $\Sb^{\eps_n,(\vartheta)} = \Sb^{\eps_m,(\vartheta)}$ on $[0, \tau_{n \wedge m}]$ for all $\vartheta \in \Theta$.
		Hence the pasted family is well defined, jointly continuous in $(\vartheta, t)$, strictly increasing in $\vartheta$ for $t > 0$,
		and solves the Jacobi SDE for each $\vartheta$. This concludes the proof by Step 1.
	\end{proof}

	\begin{assumption} \label{assum:Y_M_l}
		There exists a universal subsidy scheme $\Yb: [0,T] \x \Omb \longrightarrow \R$ such that
		$$
			Y^{\ell}_t = \Yb_t ( W^{\ell}_{t \wedge \cdot}),
			~t \in [0,T], 
			~\mbox{a.s.},
			~\mbox{for all}~ \ell \in [0,1],
		$$
		where $\Yb$ is bounded and optional as a process defined on $\Omb$, and is upper semi-continuous in expectation under the Wiener measure on $\Omb$.
	\end{assumption}

	\begin{remark}
		The subsidy scheme is universal for different producers in the sense that it is the same functional of the noise $W^{\ell}$ impacting producer $\ell \in [0,1]$.
		In particular, $Y^{\ell}$ is adapted to the natural filtration generated by $W^{\ell}$ which is identical to that generated by $S^{\ell}$ (up to the completion).
		Indeed, as a strong solution to the SDE, $S^{\ell}$ is adapted to the (completed/augmented) filtration generated by $W^{\ell}$.
		At the same time, since the process $S^{\ell}$ never touches the boundary points $0$ and $1$, one can compute $W^{\ell}$ from the path of $S^{\ell}$,
		so that $W^{\ell}$ is adapted to the (completed) filtration generated by $S^{\ell}$.
	\end{remark}

	Let us denote by $\V^+$ the space of non-decreasing and left-continuous paths on $[0,T]$ taking values in $[-1, 1]$,
	which is clearly a compact Polish space under the L\'evy metric:
	$$
		d_L (v^1, v^2) ~:=~ \inf \left\{ \eps > 0 ~:
        \begin{array}{l}
        v^1 \big( (t - \eps) \vee 0 \big) - \eps \le v^2(t), \\
        v^2 \big( (t - \eps) \vee 0 \big) - \eps \le v^1(t),
        \end{array}
        \quad \mbox{for all}~t \in [0,T] \right\}.
	$$
Since $\1_{\{x \ge \ell\}} = \1_{\{\pi(x) \ge \ell\}}$ for all $\ell \in [0,1]$ and $x \in [-\infty, \infty]$, where $\pi(x) := (x \vee (-1)) \wedge 1$,
	a non-decreasing path $v$ with values in $[-\infty,\infty]$ enters the aggregate supply only through its truncation $\pi \circ v$.
	We shall always identify such a path with $\pi \circ v \in \V^+$ when computing aggregate supplies.
	Note that $\pi$ is non-decreasing and $1$-Lipschitz, so that $d_L(\pi \circ v^1, \pi \circ v^2) \le d_L(v^1, v^2)$.

	For a deterministic aggregate renewable-supply path $R$, we use the notation
		\begin{equation} \label{eq:def_fb}
			P^R_t:=\inf \big \{ p \ge 0 ~: (D_t - R_t)_+ \le F_0(p) \big\} \wedge \Pb,
			\quad
			\fb^R(t,\omb,\ell):=e^{-\rho t} \big( - M \Sb^\ell_t(\omb) P^R_t + C_t \big),
			~~ \ell \in [0,1].
		\end{equation}
		We extend $\fb^R(t,\omb,\cdot)$ to the whole real line linearly with slope one, i.e.\
		$\fb^R(t,\omb,\ell) := \fb^R(t,\omb,1) + (\ell - 1)$ for $\ell > 1$ and $\fb^R(t,\omb,\ell) := \fb^R(t,\omb,0) + \ell$ for $\ell < 0$.
		This extension is used whenever $\fb^R$ is evaluated at a signal value outside $[0,1]$, as in \eqref{eq:BEK_rep} and \eqref{eq-representation} below;
		it does not affect the aggregate supply, which only involves $\1_{\{L \ge \ell\}}$ for $\ell \in [0,1]$.
		Since $\ell \mapsto \Sb^\ell_t$ is non-increasing (Lemma \ref{lemm:increasing}) and $P^R_t \ge 0$, the extended map $\ell \mapsto \fb^R(t,\omb,\ell)$ is non-decreasing on $\R$.

	\begin{theorem} \label{thm:existence}
		Let Assumptions \ref{assum:wellposedness} and \ref{assum:Y_M_l} hold true so that the subsidy scheme is induced by the universal process $\Yb$. Denote by $\overline{\Tc}$ the collection of all $\Fbb$-stopping times taking values in $[0,T]$.
		Then there exist a Borel function $R : [0,T] \longrightarrow [0, \Rb]$ and an $\Fbb$-optional process $\Lb$ on $\Omb$ such that
		\begin{equation} \label{eq:BEK_rep}
			\Yb_{\tau} = \E^{\Pbb} \Big [\Yb_T +\int_\tau^T  \fb^{R} \Big( t,\cdot, \sup_{s \in [\tau,t)} \Lb_s \Big) dt \Big | \Fcb_\tau \Big],
			~~\mbox{for all}~ \tau \in \overline{\Tc},
		\end{equation}
		with the convention $\sup_{s\in[\tau,t)}\Lb_s:=\Lb_\tau$ when $t=\tau$, and such that
		\begin{equation} \label{eq:m_rep}
			R_t
			~=~
			M \int_0^1 \E^{\Pbb}[\Sb_t^{\ell}\1_{\{\widehat L_t\ge\ell\}}] \gamma(d \ell),
			\qquad \mbox{for a.e.}~ t\in[0,T],
		\end{equation}
		where
		$$
			\widehat L_t:=\sup_{0\le s<t}\Lb_s ~~(t > 0),\qquad \widehat L_0:=-\infty,
		$$
		is non-decreasing and left-continuous on $(0,T]$. Moreover, let
		\begin{equation}\label{eq:taub_rep}
			\hat\tau_\ell:=\taub_\ell(W^\ell),\qquad
			\taub_\ell:=\inf\{t\in[0,T):\Lb_t\ge\ell\}\wedge T,
			\qquad \mbox{for each}~\ell\in[0,1],
		\end{equation}
		with $\inf\varnothing:=+\infty$.
		Then $(\hat \tau_{\ell})_{\ell \in [0,1]}$ is a Nash equilibrium solution to the MFG of timing of the electricity market in Definition \ref{def:MFG_solution},
		with electricity price given by $(P^R_t)_{t \in [0,T]}$ (up to a Lebesgue-null set of times).
	\end{theorem}
	\begin{proof}
	$\mathrm{(i)}$ 
 	Let $\mathbb{L}^0(\bar{\Omega}, \V^+ )$ be the space of all $\Fcb_T$-measurable random variables taking values in $\mathbb{V}^+$ which is equipped with the convergence in probability.
 We also define the total variation of a function $\varphi \in \mathbb{L}^1([0,T])$ by 
 \begin{align*}
 V(\varphi,[0,T]):=\sup \left\{\int_0^T \psi'(t)\varphi(t)dt: \psi \in C^1([0,T]), \,\, |\!|\psi |\!|_\infty \leq 1 \right\}.
 \end{align*}
  For a function $\varphi$ with bounded variation, we define the norm
 \begin{align*}
|\!|\varphi|\!|_{BV}:= |\!|\varphi|\!|_{\mathbb{L}^1}+V(\varphi,[0,T])
\end{align*}
We introduce the following space of functions with uniformly bounded total variation:
 $$
 	K := \big\{ \chi \in \mathbb{L}^1([0,T]) : 0 \le \chi_t \le \Rb ~\mbox{for a.e.}~ t \in [0,T], ~~ |\!| \chi|\!|_{\textsc{BV}} \leq C \big\},
 	\qquad
 	C := M\big(2 + T + \kappa T\big),
 $$
 where $\Rb = M\max\{s_0,\bar\theta\}$ is the constant in Assumption \ref{assum:wellposedness}.(iii).
 For each $\Fbb$-optional process $L \in \mathbb{L}^0(\bar{\Omega}, \V^+ )$, define
	$$
		\Psi(L)_t 
		~:=~
		M \int_0^1 \E^{\Pbb}[\Sb_t^{\ell} \1_{\{ L_t \ge \ell \}}] \gamma(d \ell),
		\qquad t \in [0,T].
	$$
 Let us first show that $\Psi(L) \in K$.
 Since $0 \le \Sb^\ell_t \le 1$ and $\E^{\Pbb}[\Sb^\ell_t] = \theta^\ell + (s_0 - \theta^\ell)e^{-\kappa t} \le \max\{s_0, \bar\theta\}$, we have $0 \le \Psi(L)_t \le \Rb \le M$, so that $|\!|\Psi(L)|\!|_{\mathbb{L}^1} \le MT$.
 To prove the bounded variation property, let $\psi:[0,T] \to \mathbb{R}$ be a $C^1$ function. For each $\ell$, define the stopping time
	$$\tau_\ell:=\inf \left\{ t \in [0,T] | L_t \geq \ell \right \} \wedge T .$$
	Notice that since $L$ is increasing, we have
	$$\1_{\{L_t \geq \ell \}}
		= 
		\1_{\{ \tau_{\ell} \leq t\}},
		~dt \x d \Pbb \mbox{-a.e.}$$
It follows that
\begin{align*}
 \int_0^1 \E^{\Pbb} \left[\int_0^T \psi'(t)\Sb_t^{\ell} \1_{\{ L_t \ge \ell \}}dt\right]\gamma(d\ell)&=\int_0^1  \E^{\Pbb} \left[\int_0^T \psi'(t)\Sb_t^{\ell} \1_{\{ \tau_\ell \le t \}}dt\right]\gamma(d\ell) \nonumber\\&= \int_0^1  \E^{\Pbb} \left[\int_{\tau_\ell}^T \psi'(t)\Sb_t^{\ell}dt\right]\gamma(d\ell).
\end{align*} 
By using It\^o's formula, we derive that
\begin{align*}
&\int_0^1  \E^{\Pbb} \left[\int_{\tau_\ell}^T \psi'(t)\Sb_t^{\ell}dt\right]\gamma(d\ell)\\
&\qquad= \int_0^1  \left(\E^{\Pbb} \left[\psi(T)\Sb_T^{\ell}-\psi(\tau_{\ell})\Sb_{\tau_{\ell}}^{\ell}\right]-\E^{\Pbb} \left[\int_{\tau_{\ell}}^T\psi(s)\kappa(\theta^{\ell}-\Sb_s^{\ell})ds\right]\right)\gamma(d\ell).
\end{align*}
Since the stochastic integral $\int_{\tau_\ell}^T \psi(s) \delta \sqrt{\Sb^\ell_s(1-\Sb^\ell_s)}\, d\Wb_s$ has a bounded integrand, its expectation vanishes, which justifies the identity above.
Since $\Sb^\ell, \theta^\ell \in [0,1]$, the bracket is bounded in absolute value by $(2 + \kappa T)|\!|\psi|\!|_\infty$, and we conclude that
\begin{align*}
\int_0^T \psi'(t)\, \Psi(L)_t\, dt ~\leq~ M(2 + \kappa T)\, |\!|\psi|\!|_{\infty}.
\end{align*}
Hence $V(\Psi(L), [0,T]) \le M(2 + \kappa T)$ and $|\!|\Psi(L)|\!|_{\textsc{BV}} \le C$, i.e. $\Psi(L) \in K$.

We first prove the continuity of the map $\Psi$. Let $L^n$ be a sequence which converges in $\mathbb{L}^0(\bar{\Omega}, \V^+ )$ to $L$. We have to prove  that:
\begin{align}\label{convergence}
	\int_0^T \left|\E^{\Pbb}\left[\int_0^1 \Sb_t^{\ell}\1_{\{L_t^n\ge \ell\}} \gamma(d\ell)\right]-\E^{\Pbb}\left[\int_0^1 \Sb_t^{\ell}\1_{\{L_t\ge \ell\}} \gamma(d\ell)\right]\right|dt \to 0.
\end{align}
Indeed, since the convergence in $\mathbb L^0(\bar\Omega,\V^+)$ is convergence in probability, it is enough to argue along an almost surely convergent subsequence. Hence, up to extracting a subsequence, assume that $d_L(L^n(\omega),L(\omega))\to0$ for $\Pbb$-a.e. $\omega$. Let $\mathbb T_{L(\omega)}$ be the set of continuity points of $L(\omega)$. Since $L(\omega)$ is monotone, $\lambda([0,T]\setminus\mathbb T_{L(\omega)})=0$. For every $t\in\mathbb T_{L(\omega)}$, the property of the L\'evy metric gives $L_t^n(\omega)\to L_t(\omega)$. Since $\gamma$ has no atom, for such $(t,\omega)$,
\[
\1_{\{L_t^n(\omega)\ge \ell\}}\longrightarrow \1_{\{L_t(\omega)\ge \ell\}},
\qquad \gamma\mbox{-a.e. }\ell\in[0,1],
\]
because the only possible exceptional value is $\ell=L_t(\omega)$.
Therefore, by dominated convergence in the type variable $\ell$,
\[
\int_0^1  \Sb_t^\ell(\omega)\1_{\{L_t^n(\omega)\ge \ell\}}\gamma(d\ell)
\longrightarrow
\int_0^1  \Sb_t^\ell(\omega)\1_{\{L_t(\omega)\ge \ell\}}\gamma(d\ell)
\]
for $dt\otimes d\Pbb$-a.e. $(t,\omega)$. Finally, the same integrable bound gives
\[
\left|
\int_0^1  \Sb_t^\ell\1_{\{L_t^n\ge \ell\}}\gamma(d\ell)
-
\int_0^1  \Sb_t^\ell\1_{\{L_t\ge \ell\}}\gamma(d\ell)
\right|
\le 2\int_0^1 \gamma(d\ell),
\]
so a second application of dominated convergence on $[0,T]\times\bar\Omega$ yields \eqref{convergence}.

It is easy to observe that the set $K$ is convex. We now show that the set $K$ is compact. Let $(\chi^n)_{n \geq 1}$ be a sequence of functions in $K$. Since, by definition of the set $K$, the sequence $(\chi^n)$ is uniformly bounded and has uniformly bounded total variation, by Helly's selection Theorem, it has a subsequence $(\chi^{n_k})_{k\geq 0}$ which converges to some limit $\chi^\star$ for a.e. $t \in [0,T]$. By the uniform boundedness property of the subsequence together with the dominated convergence Theorem, we obtain that $\chi^{n_k} \longrightarrow \chi^\star$ in $\mathbb{L}^1([0,T])$.

Furthermore, by the lower semicontinuity property of the total variation functional with respect to the $\mathbb{L}^1$-norm, we obtain 
\begin{align}
V(\chi^\star, [0,T]) \leq \lim \inf_{n \to \infty} V(\chi^{n_k}, [0,T]) \leq C. 
\end{align}
It follows that $\chi^\star \in K$, and therefore the set $K$ is sequentially compact for the topology induced by $|\!|\cdot |\!|_{\mathbb{L}^1}$. Since the space  $\mathbb{L}^1$ is metric, we get the compactness of the set $K$.

			Recall that $\ell\mapsto \Sb_t^\ell$ is continuous and strictly decreasing (Lemma \ref{lemm:increasing}), and that $\fb^R(t,\omb,\cdot)$ is extended outside $[0,1]$ linearly with slope one (see after \eqref{eq:def_fb}). Let $R \in K$. Since $R_t \le \Rb < D_t$ for a.e.\ $t$, Remark \ref{rem:positive_price} gives $P^R_t > 0$ for a.e.\ $t$ (we may modify $R$ on a null set so that this holds for all $t$, which does not affect \eqref{eq:BEK_rep}).
		Since $P^R_t > 0$ and $\ell \mapsto \Sb_t^{\ell}$ is strictly decreasing for $t > 0$,
		by its definition in \eqref{eq:def_fb}, $\ell \mapsto \fb^R(t, \omb, \ell)$ is continuous and strictly increasing from $-\infty$ to $\infty$.

		Moreover, as $\Sb^\ell_t$ is uniformly bounded for $\ell\in[0,1]$, and $P^R_t$ and $C_t$ are uniformly bounded for $t\in[0,T]$,
	it is clear that 
	$$
		\E^{\Pbb} \Big[ \int_0^T \big| \fb^R (t, \ell) \big| dt \Big]
		~<~
		\infty. 
	$$
		Let $(R^n)_{n \ge 1}$ be a sequence in $\mathbb{L}^1([0,T])$ such that $R^n \longrightarrow R^\infty \in \mathbb{L}^1([0,T])$. By the Lipschitz continuity of the price map $R\mapsto P^R$ on bounded sets (note that $P^R_t = F_0^{-1}\big((D_t - R_t)_+ \wedge F_0(\Pb)\big)$ and $F_0^{-1}$ is Lipschitz on $[0, F_0(\Pb)]$ by Assumption \ref{assum:wellposedness}.(i)), we have $P^{R^n}\longrightarrow P^{R^\infty}$ in $\mathbb{L}^1([0,T])$.
		It follows by dominated convergence theorem that
	$$
		\lim_{n \to \infty} \E^{\Pbb} \Big[ \int_0^T | \fb^{R^n}(s, \ell) - \fb^{R^{\infty}}(s, \ell) | ds \Big] =0.
	$$
	
For each $R$, let $L^R$ denote the optional representation signal for
$(\Yb,\fb^R)$, and set
\[
\hat L_t^R:=\sup_{0\le s<t}L_s^R\quad(t>0),\qquad \hat L_0^R:=-\infty.
\]
By Theorem 3.1 in \cite{HeTanZou}, applied with the fixed terminal process
$\Yb$ and the driver $\fb^R$, the convergence condition above implies that
$\hat L^{R^n}\to\hat L^{R^\infty}$ in probability under the L\'evy metric. Since $d_L(\pi\circ v^1, \pi \circ v^2) \le d_L(v^1,v^2)$, the same holds for the truncated signals $\pi \circ \hat L^{R^n} \to \pi \circ \hat L^{R^\infty}$, which take values in $\V^+$, and $\Psi(\hat L^R) = \Psi(\pi \circ \hat L^R)$. Hence the application $R \mapsto {\pi \circ} \hat{L}^R$ is continuous from $K$ to $\mathbb{L}^0(\bar{\Omega}, \mathbb{V}^+)$. Furthermore, we have shown the continuity of the map $L \mapsto \Psi(L)$ from $\mathbb{L}^0(\bar{\Omega}, \mathbb{V}^+)$ to $K$. We therefore get the continuity of the map $\Phi:K \to K$, $R \mapsto \Psi(\hat{L}^R)$. We  can then conclude with Schauder fixed-point theorem for the existence
	of a fixed point $R^\star \in K$  such that $R^\star = \Phi(R^\star).$ It follows that there exists a process $\Lb$ on $\Omb$ such that \eqref{eq:BEK_rep}-\eqref{eq:m_rep} hold true.

	\noindent $\mathrm{(ii)}$ Let $R$ be the fixed point obtained at the previous item. Let $\taub_{\ell}$ be defined by \eqref{eq:taub_rep}, then by the Bank--El Karoui representation argument used in \cite{HeTanZouExit} (see also \cite{aid2026exit}), we know that it is an optimal solution to the optimal stopping problem 
	$$
		\sup_{\tau \in \overline \Tc} \E^{\Pbb} \Big[ \int_0^{\tau} \fb^R(t,\cdot,\ell) dt + \Yb_{\tau} \Big],
	$$
	with $\overline \Tc$ as in the statement of the theorem.
	Further, $\Sb^\ell$ and $S^{\ell}$ follow the same SDE, using respectively the Brownian motion $\Wb$ and $W^{\ell}$.
	Then $\hat \tau_{\ell} := \taub_{\ell} (W^{\ell})$ is solution to the optimal stopping problem \eqref{eq:optstop} by setting $P_t := P^{R}_t$ in \eqref{eq:optstop}.
	At the same time, we notice that
\[
\E\big[S_t^\ell\1_{\{t\ge\hat\tau_\ell\}}\big]
=\E^{\Pbb}\big[\Sb_t^\ell\1_{\{t\ge\taub_\ell\}}\big].
\]
Using the definition of $\widehat L$, the atomlessness of $\gamma$ and Fubini's theorem, we obtain
\[
\begin{aligned}
R^{\hat\tau}_t
&=M\int_0^1\E\big[S_t^\ell\1_{\{t\ge\hat\tau_\ell\}}\big]\gamma(d\ell)\\
&=M\int_0^1\E^{\Pbb}\big[\Sb_t^\ell\1_{\{\widehat L_t\ge\ell\}}\big]\gamma(d\ell)
=R_t,\qquad\text{for a.e. }t\in[0,T].
\end{aligned}
\]
	Here $R^{\hat\tau}$ is the aggregate supply \eqref{eq:total_supply} generated by $(\hat\tau_\ell)_{\ell\in[0,1]}$.
	Since $R^{\hat\tau} = R$ a.e., the corresponding prices \eqref{eq:electricity_Pt} satisfy $P^{R^{\hat\tau}} = P^R$ a.e.\ on $[0,T]$;
	as the price only enters \eqref{eq:optstop} through a $dt$-integral, $\hat\tau_\ell$ is also optimal for \eqref{eq:optstop} with the price $P^{R^{\hat\tau}}$.
	We then conclude that $(\hat \tau_{\ell})_{\ell \in [0,1]}$ is indeed a Nash equilibrium solution to the MFG of timing of the electricity market in the sense of Definition \ref{def:MFG_solution}.
\end{proof}

\subsection{Uniqueness of the equilibrium electricity price process}

	Let us now provide a uniqueness result on the equilibrium electricity price process, which follows mainly the approach in \cite{AidDT}.
	\begin{theorem} \label{thm:uniqueness}
		Suppose that Assumption \ref{assum:wellposedness}.$\mathrm{(i)}$ holds true.
		Let $(\tau^{1}_{\ell})_{\ell \in [0,1]}$ and $(\tau^{2}_{\ell})_{\ell \in [0,1]}$ be two Nash equilibrium solutions to the MFG of timing in the electricity market,
		and $(P^1_t)_{t \in [0,T]}$ and $(P^2_t)_{t \in [0,T]}$ be the corresponding electricity price as defined in \eqref{eq:electricity_Pt}.
		Then $\mathrm{Leb}( \{t \in [0,T] :P^1_t \neq P^2_t\}) = 0$, where $\mathrm{Leb}$ denotes the Lebesgue measure.
	\end{theorem}
	\begin{proof}
		By the optimality of $(\tau^{1}_{\ell})_{\ell \in [0,1]}$ and $(\tau^{2}_{\ell})_{\ell \in [0,1]}$ as Nash equilibria, 
		we obtain, for each $\ell \in [0,1]$,
		\begin{align}\label{eq:Nash_Opt1}
			\mathbb{E}\Big [\int_0^{\tau^{1}_{\ell}} f^{\ell}(t,\cdot,P^1_t)dt+Y^\ell_{\tau^{1}_{\ell}}\Big]
			~\geq~
			\mathbb{E}\Big [\int_0^{\tau^{2}_{\ell}} f^{\ell}(t,\cdot,P^1_t)dt+Y^\ell_{\tau^{2}_{\ell}}\Big],
		\end{align}
		and
		\begin{align}\label{eq:Nash_Opt2}
			\mathbb{E}\Big[\int_0^{\tau^{2}_{\ell}} f^{\ell}(t,\cdot,P^2_t)dt+Y^\ell_{\tau^{2}_{\ell}}\Big] 
			~\geq~
			\mathbb{E}\Big[\int_0^{\tau^{1}_{\ell}} f^{\ell}(t,\cdot,P^2_t)dt+Y^\ell_{\tau^{1}_{\ell}}\Big].
		\end{align}
		By subtracting $\eqref{eq:Nash_Opt2}$ from $\eqref{eq:Nash_Opt1}$, we obtain:
		\begin{align}\label{eq:Nash_Opt_Ineq}
			&~~~~~~~~~
			\mathbb{E}\Big[\int_0^{\tau^{1}_{\ell}} \left(f^{\ell}(t,\cdot,P^1_t)-f^{\ell}(t,\cdot,P^2_t)\right)dt\Big] \nonumber \\
			\geq~~&
			\mathbb{E}\Big[\int_0^{\tau^{2}_{\ell}} \left(f^{\ell}(t,\cdot,P^1_t)-f^{\ell}(t,\cdot,P^2_t)\right)dt\Big].
		\end{align}
		Let us denote 
		$$
			R^{1,\ell}_t 
			~:=~
			M ~\E\big[ S^{\ell}_t \1_{\{ t \ge \tau^1_{\ell} \}} \big]
			~~\mbox{and}~~
			R^{2,\ell}_t 
			~:=~
			M ~\E\big[ S^{\ell}_t \1_{\{ t \ge \tau^2_{\ell} \}} \big],
		$$
		which represent the renewable-supply contribution from class $\ell$ in the two Nash equilibria.
		Then it follows by \eqref{eq:Nash_Opt_Ineq}, together with the definition of $f^{\ell}$, that
		$$
			\int_0^T  e^{-\rho t}\left( P^1_t - P^2_t\right) \big( R_t^{1, \ell} - R_t^{2, \ell} \big)dt 
			~\geq~
			0.
		$$
		Taking the integral with respect to $\ell$, one obtains
		\begin{align}\label{eq:PR_ineq}
			\int_0^T e^{-\rho t} \big(P^1_t - P^2_t \big) \big( R_t^{1} - R_t^{2} \big ) dt 
			~\geq~
			0,
		\end{align}
		where
		$$
				R^1_t := \int_0^1 R_t^{1,\ell} \gamma(d \ell)
				~~\mbox{and}~~
				R^2_t := \int_0^1 R_t^{2,\ell} \gamma(d \ell)
		$$
		represent the total renewable supply processes in the two equilibria (see also \eqref{eq:total_supply}).
		 
		\vspace{0.5em}
		
		Let us consider $t \in [0,T]$ such that $P^1_t \neq P^2_t$.
		In the first case that $P^1_t > P^2_t$, we have $P^2_t<\overline P$.
		Thus the second price is not constrained by the price cap, while the first price may be capped.
		By \eqref{eq:electricity_Pt} and the continuity and strict monotonicity of $F_0$, one obtains
		$$
			(D_t-R^{1}_t)^{+} \geq F_0(P_t^1),
			~~~
			(D_t-R^{2}_t)^{+} = F_0(P_t^2),
			~~\mbox{and}~~
			D_t-R^{1}_t > 0.
		$$
		By the strictly increasing property of $F_0$, it follows that
		\begin{align*}
			(P_t^1-P_t^2)(R_t^1-R_t^2) 
			&~\leq~ 
			(P_t^1-P_t^2) \big(D_t-F_0(P_t^1)-R_t^2 \big) \\
			&~=~
			(P_t^1-P_t^2)\left((D_t-R_t^2)^{+}-(D_t-R_t^2)^{-}-F_0(P_t^1)\right) \\
			&~=~ (P_t^1-P_t^2)\left(F_0(P_t^2)-(D_t-R_t^2)^{-}-F_0(P_t^1)\right) \\
			&~\leq~
			(P_t^1-P_t^2)(F_0(P_t^2)-F_0(P_t^1))
			~<~
			0.
		\end{align*}
		In the other case that $P^2_t > P^1_t$, one obtains by similar argument that
		$$
			(P_t^1-P_t^2)(R_t^1-R_t^2)
			~=~
			(P_t^2-P_t^1)(R_t^2-R_t^1)
			~<~
			0.
		$$
		Thus the integrand in \eqref{eq:PR_ineq} is strictly negative whenever $P_t^1\neq P_t^2$, and is zero otherwise.
		Since \eqref{eq:PR_ineq} states that its integral is nonnegative, we conclude that $\mathrm{Leb}( \{t \in [0,T] :P^1_t \neq P^2_t\}) = 0$.
	\end{proof}

\section{The optimal subsidy scheme problem}
\label{sec:subsidy}

	Let us always assume Assumptions \ref{assum:wellposedness} and \ref{assum:Y_M_l} in this section,
	so that given a universal subsidy scheme $\Yb$, 
	there exists a Nash equilibrium solution  $(\hat \tau^{\Yb}_{\ell})_{\ell \in [0,1]}$.
	Moreover, all possible solutions provide the same electricity price process $(P^{\Yb}_t)_{t \in [0,T]}$.
	We will now study the optimal subsidy scheme problem.

	\vspace{0.5em}
	
	Let $\xi: \Omb \longrightarrow \R$ be a bounded random variable, and
	$$
		\Ycb
		~:=~
		\big\{ \Yb: [0,T] \x \Omb \to \R ~: ~\Yb~\mbox{is}~\Fbb\mbox{-optional, USCE, uniformly bounded, and}~\Yb_T \ge \xi \big\}.
	$$
		
		For $\Yb \in \Ycb$, let $\mathfrak{E}(\Yb)$ denote the set of all pairs $(R, \Lb)$ satisfying the conclusions \eqref{eq:BEK_rep}--\eqref{eq:m_rep} of Theorem \ref{thm:existence}; by Theorem \ref{thm:existence}, $\mathfrak{E}(\Yb) \neq \varnothing$.
		Each $(R, \Lb) \in \mathfrak{E}(\Yb)$ induces the Nash equilibrium $(\taub_{\ell})_{\ell \in [0,1]}$ given by \eqref{eq:taub_rep}, whose aggregate renewable production coincides with $R$ for a.e.\ $t$:
			$$
				R_t
				~=~
				M \int_0^1  \E^{\Pbb} \big[ \Sb_t^\ell \1_{\{ t \ge \taub_{\ell} \}} \big] \gamma(d\ell),
				\qquad \mbox{for a.e.}~ t \in [0,T].
			$$
		Theorem \ref{thm:uniqueness} only ensures the uniqueness of the equilibrium price, and different elements of $\mathfrak{E}(\Yb)$ may lead to different subsidy costs.
		Following the usual convention in principal--agent problems, we assume that, when several equilibria exist, the producers coordinate on an equilibrium that is the most favorable to the regulator.
		
		Let $P_c$ be the carbon price and let $f_c$ be the carbon conversion factor of conventional electricity production, i.e., the amount of $\mathrm{CO}_2$ emitted per unit of conventional electricity production.
		The social planner aims at minimizing the carbon externality cost of the residual demand $(D_t-R_t)_+$, which is met by conventional electricity production, together with the subsidy cost:
		\begin{align}\label{eq:principal}
			V_0
			~:=~
			\inf_{\Yb \in \Ycb} ~\inf_{(R, \Lb) \in \mathfrak{E}(\Yb)}~ J\big(\Yb; R, \Lb\big),
		\end{align}
		where, with $(\taub_\ell)_{\ell \in [0,1]}$ induced by $\Lb$ through \eqref{eq:taub_rep},
		$$
			J\big(\Yb; R, \Lb\big)
			~:=~
			\E^{\Pbb} \Big[
				\int_0^T e^{-\rho t} f_c P_c \big(D_t - R_t\big)_+ dt 
				+
					\int_0^1 \Yb_{\taub_{\ell} } \gamma(d\ell)
			\Big].
		$$

		As it is generally difficult to compute the Nash equilibrium solution $(\taub_{\ell})_{\ell \in [0,1]}$ given a subsidy scheme $\Yb$,
		we will follow \cite{HeTanZouExit} to reformulate the problem $V_0$ in \eqref{eq:principal} into another optimization problem.
		Fix an arbitrary $\eps>0$ and denote
		$$
			\Lcb^+
		~:=~
				\big\{ \Lb^+: [0,T] \x \Omb \longrightarrow [-\eps, 1] ~: 
						\Lb^+ ~\mbox{is}~\Fbb
						\mbox{-optional and non-decreasing}.
					\big\}.
			$$

			We first provide a technical lemma, following Lemma 2.5 of \cite{HeTanZouExit}.
			For each $\Lb^+ \in \Lcb^+$, define the induced aggregate renewable-supply path by
			\begin{equation}\label{eq:R_Lplus}
				R^{\Lb^+}_t
				:=
				M \int_0^1 \E^{\Pbb}\big[\Sb_t^\ell \1_{\{\Lb^+_t \ge \ell\}}\big]\gamma(d\ell),
				\qquad t\in[0,T].
			\end{equation}

				\begin{lemma} \label{lemm:L2Y}
					Let $\Lb^+ \in \Lcb^+$.
					Then there exists a process $\Yb^{\Lb^+} \in \Ycb $ such that $\Yb_T^{\Lb^+} = \xi$ and
			\begin{equation}\label{eq-representation}
				\Yb^{\Lb^+}_{\tau} 
				~=~
					\E^{\Pbb} \Big[  \Yb^{\Lb^+}_T + \int_\tau^T  \fb^{R^{\Lb^+}} (t, \cdot,\sup_{s \in [\tau,t)} \Lb^+_s)dt \Big |\Fcb_\tau \Big], 
					~~\forall \tau \in \overline \Tc.
			\end{equation}

		\end{lemma}
		\begin{proof}
			Write $R:=R^{\Lb^+}$. Since $\Lb^+$ is non-decreasing, $\sup_{s \in [\tau,t)} \Lb^+_s = \Lb^+_{t-}$ for $t > \tau$,
			so the integrand in \eqref{eq-representation} does not depend on $\tau$ for $dt$-a.e.\ $t$.
			Let
			$$
				X_t ~:=~ \xi + \int_t^T \fb^{R}(s,\cdot,\Lb^+_{s-})\,ds, \qquad t \in [0,T].
			$$
			Since $\Sb^\ell_t \in [0,1]$, $P^R_t \le \Pb$, $C$ is bounded and $\xi$ is bounded,
			$\fb^R$ is bounded on $[0,T] \x \Omb \x [-\eps,1]$, so $X$ is a bounded process with continuous paths.
			Let $\Yb^{\Lb^+}$ be the $\Fbb$-optional projection of $X$. Then $\Yb^{\Lb^+}_T = \xi$, $\Yb^{\Lb^+}$ is bounded,
			and for every $\tau \in \overline \Tc$ one has $\Yb^{\Lb^+}_\tau = \E^{\Pbb}[X_\tau | \Fcb_\tau]$, which is \eqref{eq-representation}.
			Finally, if $(\tau_n)_{n \ge 1} \subset \overline \Tc$ converges to $\tau \in \overline \Tc$, then
			$\E^{\Pbb}[\Yb^{\Lb^+}_{\tau_n}] = \E^{\Pbb}[X_{\tau_n}] \to \E^{\Pbb}[X_\tau] = \E^{\Pbb}[\Yb^{\Lb^+}_\tau]$
			by continuity and boundedness of $X$ and dominated convergence. Hence $\Yb^{\Lb^+}$ is USCE and $\Yb^{\Lb^+} \in \Ycb$.
		\end{proof}

		\begin{theorem}\label{thm:regulator_equivalent}
			$\mathrm{(i)}$ The social planner's problem \eqref{eq:principal} is equivalent to 
			\begin{align}\label{eq:equivalent}
					\inf_{\Lb^+ \in \Lcb^+} 
					~\E^{\Pbb} \Big[ 
				&
				\int_0^T e^{-\rho t} f_c P_c \Big( D_t- M \int_0^1 \E ^{\Pbb} \big[ \Sb_t^\ell \1_{ \{\Lb^+_{t} \geq \ell \} } \big] \gamma(d \ell) \Big)_+  dt  \nonumber \\
				&~~~~~~~~~~~~~~~+ \int_0^1 \Big( \int_0^T \fb^{R^{\Lb^+}}(t,\cdot, \Lb^+_{t}) \1_{ \{ \Lb^+_{t} \geq \ell \} } dt + \xi \Big) \gamma (d \ell)  \Big],
				\end{align}
				where $R^{\Lb^+}$ is defined in \eqref{eq:R_Lplus}.
			
			\vspace{0.5em} 
			
			\noindent $\mathrm{(ii)}$ 
			Let $\Lb^{*,+} \in \Lcb^+$ be an optimizer to \eqref{eq:equivalent}, 
			and $\Yb^*$ be the corresponding optional process as in Lemma \ref{lemm:L2Y}. 
			Then $\Yb^*$ is an optimal solution to the initial problem \eqref{eq:principal}. 
		
		\vspace{0.5em} 
		
		\noindent $\mathrm{(iii)}$ 
		Conversely, let $(\Yb^*, R^*, \Lb^*)$, with $(R^*, \Lb^*) \in \mathfrak{E}(\Yb^*)$, be an optimizer to \eqref{eq:principal}.
		Then $\Lb^{*,+}_t := \big(\sup_{s \in [0,t)} \Lb^*_s \vee (-\eps)\big) \wedge 1$ is an optimal solution to \eqref{eq:equivalent}.
	\end{theorem}

		\begin{proof}
			$\mathrm{(i.a)}$ Let $\Yb \in \Ycb$,
			and $(R, \Lb) \in \mathfrak{E}(\Yb)$, with induced equilibrium $(\taub_\ell)_{\ell \in [0,1]}$.
			Let us define
			$$
				\Lb^+_t 
				~:=~ 
				\Big(\sup_{s \in [0,t)} \Lb_s \vee (-\eps)\Big) \wedge 1 ~=~ \big(\widehat L_t \vee (-\eps)\big) \wedge 1,
				~~t \in [0,T]. 
			$$
			Then $\Lb^+ \in \Lcb^+$ and $\1_{\{\Lb^+_t \ge \ell\}} = \1_{\{\widehat L_t \ge \ell\}}$ for all $\ell \in [0,1]$,
			so that, by \eqref{eq:m_rep}, $R^{\Lb^+} = R$ a.e.\ and hence $\fb^{R^{\Lb^+}} = \fb^R$ for a.e.\ $t$.
			Using \eqref{eq:BEK_rep} at $\tau = \taub_\ell$ and $\Yb_T \ge \xi$, we obtain
				\begin{align*}
					J(\Yb; R, \Lb)
					~\blue{=}~&
					\E^{\Pbb} \Big[ \int_0^T e^{-\rho t}f_c P_c \Big( D_t - M \int_{0}^{1} \E^{\Pbb} \big[ \Sb_t^\ell \1_{\{  t \geq \taub_{\ell} \}} \big] ~\gamma(d \ell) \Big)_+ dt 
						+
						\int_0^1 \Yb_{\taub_{\ell} } \gamma(d \ell) \Big] \\
					~\mathrel{\geq}~&
					\E^{\Pbb} \Big[ \int_0^T e^{-\rho t} f_c P_c \Big( D_t - M \int_{0}^{1} \E^{\Pbb} \big[ \Sb_t^\ell \1_{\{  t \geq \taub_{\ell} \}} \big] ~\gamma(d \ell) \Big)_+ dt  \\
					&~~~~~~~~~~~~
						+ \int_0^1 \Big( \int_0^T \1_{ \{t \geq \taub_{\ell} \}} \fb^{R^{\Lb^+}} \Big(t,\cdot, \sup_{s \in [ \taub_{\ell}, t) } \Lb_s \Big)dt  + \xi \Big) \gamma(d \ell) 
					\Big].
				\end{align*}
			Recall that  
			$$
				\taub_{\ell} ~=~ \inf \big\{ t \ge 0 ~: \Lb_t \ge \ell \big\},
			$$ 
			then
			$$
				\sup_{s \in [\taub_{\ell}, t ) } \Lb_s = \sup_{s \in [0,t )} \Lb_s = {\widehat L_{t}}
				~\mbox{on}~
				\{ t > \taub_{\ell} \};
				~~\mbox{and}~~
				\{  t > \taub_{\ell} \} \subset \{ \Lb^+_{t} \ge \ell \} \subset \{t \ge \taub_{\ell}\}.
			$$
			Moreover, on $\{t > \taub_\ell\}$ one has $\widehat L_t \ge \ell \ge 0$, so that $\Lb^+_t = \widehat L_t \wedge 1 \le \widehat L_t$,
			and since $\ell' \mapsto \fb^{R}(t,\cdot,\ell')$ is non-decreasing, $\fb^{R}(t,\cdot,\widehat L_t) \ge \fb^{R}(t,\cdot,\Lb^+_t)$ there.
			We therefore deduce that
			\begin{align*}
				J(\Yb; R, \Lb)
				~\ge~&
				\E^{\Pbb} \Big[ \int_0^T e^{-\rho t} f_c P_c \Big( D_t - M \int_{0}^{1} \E^{\Pbb} \big[ \Sb_t^\ell \1_{\{ \Lb^+_t \ge \ell \}} \big] ~\gamma(d \ell) \Big)_+ dt  \\
				&~~~~~~~~~~~~
					+ \int_0^1 \Big( \int_0^T \1_{ \{\Lb^+_t \ge \ell \}} \fb^{R^{\Lb^+}} \big(t,\cdot, \Lb^+_{t} \big)dt  + \xi \Big) \gamma(d \ell) 
				\Big].
			\end{align*}
			Taking the infimum over $(R, \Lb) \in \mathfrak{E}(\Yb)$ and $\Yb \in \Ycb$, the value of \eqref{eq:principal} is greater than that of \eqref{eq:equivalent}.

			\vspace{0.5em}

			\noindent $\mathrm{(i.b)}$ Now let $\Lb^+ \in \Lcb^+$, and let $\Yb$ be the corresponding optional process as in Lemma \ref{lemm:L2Y}. 
			
			Let us check that $(R^{\Lb^+}, \Lb^+) \in \mathfrak{E}(\Yb)$.
			First, \eqref{eq-representation} is exactly \eqref{eq:BEK_rep} with $(R, \Lb) = (R^{\Lb^+}, \Lb^+)$.
			Second, since $\Lb^+$ is non-decreasing, $\widehat L_t = \sup_{s<t}\Lb^+_s = \Lb^+_{t-}$ differs from $\Lb^+_t$ only at the (at most countably many) jump times of $\Lb^+(\omb)$;
			by Fubini's theorem, $\1_{\{\widehat L_t \ge \ell\}} = \1_{\{\Lb^+_t \ge \ell\}}$ for $dt \otimes d\Pbb$-a.e.\ $(t,\omb)$ and every $\ell$,
			so that \eqref{eq:m_rep} holds with $R = R^{\Lb^+}$.
			Let $(\taub_\ell)_{\ell\in[0,1]}$ be the induced equilibrium.
			Using \eqref{eq-representation} at $\tau = \taub_\ell$, $\Yb_T = \xi$, the identity $\sup_{s \in [\taub_\ell, t)} \Lb^+_s = \Lb^+_{t-}$ on $\{t > \taub_\ell\}$,
			and the fact that $\{t > \taub_\ell\}$, $\{\Lb^+_t \ge \ell\}$ and $\{\Lb^+_{t-} \ge \ell\}$ coincide up to a $dt \otimes d\Pbb$-null set, we obtain
			
			\begin{align*}
				J(\Yb; R^{\Lb^+}, \Lb^+)
				~=~&
				\E^{\Pbb} \Big[ 
				\int_0^T e^{-\rho t} f_c P_c \Big( D_t- M \int_0^1 \E ^{\Pbb} \big[ \Sb_t^\ell \1_{ \{\Lb^+_{t} \geq \ell \} } \big] \gamma(d \ell) \Big)_+  dt  \nonumber \\
				&~~~~~~~~~~~~~~~+ \int_0^1 \Big( \int_0^T \fb^{R^{\Lb^+}}(t,\cdot,\Lb^+_{t}) \1_{ \{ \Lb^+_{t} \geq \ell \} } dt + \xi \Big) \gamma (d \ell)  \Big],
			\end{align*}
			Since $V_0 \le J(\Yb; R^{\Lb^+}, \Lb^+)$, this implies that the value of \eqref{eq:equivalent} is greater than that of \eqref{eq:principal},
			and hence we obtain the equivalence between \eqref{eq:equivalent} and \eqref{eq:principal}.

			\vspace{0.5em}
			
			\noindent $\mathrm{(ii), (iii)}$ To conclude the proof of the equivalence of the optimizers of the two problems, it is enough to apply the same arguments as in Theorem 2.2 of \cite{HeTanZouExit}.
		\end{proof}		

Furthermore, we can reformulate (\ref{eq:equivalent}) as an \textit{ordered multiple stopping problem}. This formulation allows us to build a discretized regulator problem on the time, state and type grids.
		\begin{theorem}[Reformulation as ordered multiple stopping problem]\label{thm:ordered_stopping}
			Let Assumptions \ref{assum:wellposedness} and \ref{assum:Y_M_l} hold true. Then the problem (\ref{eq:principal}) is equivalent to
				\begin{align}\label{eq:stopping_equivalent}
					\inf_{ \{\tau_{\ell}  \}_{\ell \in [0,1]}}
				~\E^{\Pbb} \Big[ 
				&
				\int_0^T e^{-\rho t} f_c P_c \Big( D_t- M \int_0^1 \E ^{\Pbb} \big[ \Sb_t^{\ell} \1_{ \{\tau_{\ell} \le t \} } \big] \gamma(d \ell) \Big)_+  dt  \nonumber \\
				&+
				\int_0^1 \Bigg(
					\int_0^T 
					\fb^{R^\tau}\big(t,\cdot, \sup \{ \ell : \tau_{\ell} \le t \}\big)
					\1_{ \{ \tau_{\ell} \le t \} } dt
					+ \xi
				\Bigg) \gamma (d \ell)  \Big],
				\end{align}
			where the infimum is taken over all families $\{\tau_{\ell}\}_{\ell \in [0,1]}$ of $\Fbb$-stopping times with values in $[0,T]$ which are non-decreasing in $\ell$,
			with the convention $\sup \varnothing := -\eps$ in $\sup\{\ell \in [0,1] : \tau_\ell \le t\}$, and
			\[
				R^\tau_t
				:=
				M \int_0^1 \E^{\Pbb}\big[\Sb_t^\ell \1_{\{\tau_\ell \le t\}}\big]\gamma(d\ell),
				\qquad t\in[0,T].
			\]
				\end{theorem}
			\begin{proof}
				Given a family of $\Fbb$-stopping times $\{\tau_{\ell}\}_{\ell \in [0,1]}$ which is non-decreasing in $\ell$, we can define $\Lb^+ \in \Lcb^+ $ by $\Lb^+_t = \sup \{ \ell \in [0,1] : \tau_{\ell} \le t \}$ 
				(with $\sup\varnothing := -\eps$). Conversely, for any $\Lb^+ \in \Lcb^+ $, we can define $	\tau_{\ell} ~=~ \inf \big\{ t \ge 0 ~: \Lb^+_t \ge \ell \big\} \wedge T$.
				
				These two maps are inverse to each other only up to versions. Indeed, let $\tau$ and $\Lb^+$ be related as above and fix $(t,\omb)$:
				if $\tau_\ell \le t$ then $\ell \le \Lb^+_t$, and if $\ell < \Lb^+_t$ then $\tau_\ell \le \tau_{\ell'} \le t$ for some $\ell' > \ell$;
				hence the sets $\{\ell \in [0,1] : \tau_\ell \le t\}$ and $\{\ell \in [0,1] : \Lb^+_t \ge \ell\}$ differ at most by the single point $\ell = \Lb^+_t$, which is $\gamma$-null since $\gamma$ has no atom.
				Moreover, starting from $\Lb^+$, the process $t \mapsto \sup\{\ell : \tau_\ell \le t\}$ lies between $\Lb^+_t$ and $\Lb^+_{t+}$,
				so it coincides with $\Lb^+_t$ except at the at most countably many jump times of $\Lb^+(\omb)$.
				Consequently $R^\tau = R^{\Lb^+}$, and the integrands below coincide $dt \otimes d\Pbb \otimes \gamma$-a.e.
				This gives the equality
				\begin{align*}
		& \int_0^T e^{-\rho t} f_c P_c
		\Big( D_t- M \int_0^1 \E ^{\Pbb}
		\big[ \Sb_t^\ell \1_{ \{\Lb^+_{t} \geq \ell \} } \big] \gamma(d \ell) \Big)_+  dt \\
		& \qquad
		+ \int_0^1 \Bigg(
			\int_0^T \fb^{R^{\Lb^+}}(t,\cdot, \Lb^+_{t})
			\1_{ \{ \Lb^+_{t} \geq \ell \} } dt
			+ \xi
		\Bigg) \gamma (d \ell) \\
		 & = 
		\int_0^T e^{-\rho t} f_c P_c
		\Big( D_t- M \int_0^1 \E ^{\Pbb}
		\big[ \Sb_t^{\ell} \1_{ \{\tau_{\ell} \le t \} } \big] \gamma(d \ell) \Big)_+  dt \\
		& \qquad
		+  \int_0^1 \Bigg(
			\int_0^T
			\fb^{R^\tau}\big(t,\cdot, \sup \{ \ell : \tau_{\ell} \le t \}\big)
			\1_{ \{ \tau_{\ell} \le t \} } dt
			+ \xi
		\Bigg) \gamma (d \ell),
				\end{align*}
			from which we deduce the equivalence of (\ref{eq:stopping_equivalent}) and (\ref{eq:equivalent}).
	\end{proof}

\section{Numerical method and experiments}
\label{sec:numerics}
\subsection{Algorithms to compute the optimal subsidy scheme problem}

This subsection develops a numerical method for the regulator problem based on the
ordered multiple-stopping formulation in Theorem~\ref{thm:ordered_stopping}.
The theoretical model is formulated with a continuum of producer types
$\ell\in[0,1]$. In the numerical algorithm, we discretize the type space and
solve the resulting discretized regulator problem. Let $\{I_j\}_{j=0}^{L-1}$ be a
partition of $[0,1]$, let $\ell_j\in I_j$ be a representative type, and define
$$
w_j:=\gamma(I_j),\qquad \vec{w}:=(w_0,\ldots,w_{L-1}),\qquad
\sum_{j=0}^{L-1}w_j=1.
$$
In the numerical experiments reported below we use $L=10$ representative types of equal weight, i.e. $w_j=1/L$.
For each type profile $\ell_j$, all policies in Section~\ref{sec:experiments} use the same joint-state grid.

Let $t_k=k\Delta t$, $k=0,\ldots,n$, with $t_n=T$. For $k<n$, entry is
decided at $t_k$ before production in $[t_k,t_{k+1})$. On the auxiliary
Brownian space, approximate the joint capacity factors by a Markov chain
$\vec{S}_k$ with state grid $\Zc_k$. Each node is a vector
$\vec{z}=(z_k^{\ell_0},\ldots,z_k^{\ell_{L-1}})\in\Zc_k$,
with scalar capacity factors $z_k^{\ell_j}$ ordered as in Lemma~\ref{lemm:increasing}.
We obtain the grid by clustering simulated joint vectors at each date.
Let $K_k(\vec{z},\vec{z}')=\Pbb(\vec{S}_{k+1}=\vec{z}'\mid\vec{S}_k=\vec{z})$.
Starting from each joint node, we simulate the capacity factors using the
same Brownian increments for all types. Each transition probability is
the fraction of draws assigned to the nearest next-date node $\vec{z}'$.

Let $q_{k,\vec{z}}:=\Pbb(\vec{S}_k=\vec{z})$ be the probability of being
at node $\vec{z}$ at date $t_k$. The probability at a given next-date
node $\vec{z}'\in\Zc_{k+1}$ is
\[
q_{k+1,\vec{z}'}
=\sum_{\vec{z}\in\Zc_k}q_{k,\vec{z}}K_k(\vec{z},\vec{z}'),
\qquad k = 0, \ldots, n - 1 .
\]
Each current node contributes its probability multiplied by the
probability of moving to $\vec{z}'$. These node probabilities are
computed before optimization.

For $\ell\in\{\ell_0,\ldots,\ell_{L-1}\}$, $\vec{z}\in\Zc_k$, and $k=0,\ldots,n$,
define the discretized remaining waiting mass
\[
\mu_{t_k}^{\vec{z},\ell}:=\Pbb(\vec{S}_k=\vec{z},\ \tau_\ell\ge t_k),
\]
and for $k<n$ the one-step entry mass
\[
\Delta\mu_{t_k}^{\vec{z},\ell}
:=\Pbb(\vec{S}_k=\vec{z},\ \tau_\ell\in[t_k,t_{k+1})).
\]
The chain starts at the deterministic node $\vec{z}_0=(s_0,\ldots,s_0)$.
Before the first entry decision, the waiting probability is
$\mu_{t_0}^{\vec{z},\ell}=q_{0,\vec{z}}=\Pbb(\vec{S}_0=\vec{z})$,
equal to $1$ at $\vec{z}_0$ and $0$ at every other node. The number of types
entering at $t_0$ is chosen deterministically, so
$\Delta\mu_{t_0}^{\vec{z}_0,\ell}\in\{0,1\}$.

For $k<n$, the waiting and entry probabilities satisfy
\[
\begin{aligned}
&0\le\Delta\mu_{t_k}^{\vec{z},\ell}\le\mu_{t_k}^{\vec{z},\ell}\le q_{k,\vec{z}},\\
&\mu_{t_{k+1}}^{\vec{z}',\ell}
=\sum_{\vec{z}\in\Zc_k}K_k(\vec{z},\vec{z}')
\bigl(\mu_{t_k}^{\vec{z},\ell}-\Delta\mu_{t_k}^{\vec{z},\ell}\bigr),
\qquad \vec{z}'\in\Zc_{k+1},\\
&\mu_{t_k}^{\vec{z},\ell_j}-\Delta\mu_{t_k}^{\vec{z},\ell_j}
\le \mu_{t_k}^{\vec{z},\ell_{j+1}}-\Delta\mu_{t_k}^{\vec{z},\ell_{j+1}},
\qquad j<L-1.
\end{aligned}
\]
In the second line, each current node contributes its waiting probability after the entry decision, multiplied by the probability of moving to $\vec{z}'$.
Waiting mass at $T$ is assigned stopping time $T$, with $Y_T=0$ and no further production.

Since the type weights sum to one, $I$ and $M$ denote total installed and potential additional capacity, respectively. Type $\ell_j$ accounts for $w_jI$ and $w_jM$ of these totals.
The continuous aggregate renewable supply is therefore approximated by the quadrature rule
$$
R_{t_k}^{L}
=
\sum_{j=0}^{L-1}w_j
\left(
I\E^{\Pbb}[\Sb_{t_k}^{\ell_j}]
+M\sum_{\vec{z}\in\Zc_k}z_k^{\ell_j}
  \bigl(q_{k,\vec{z}}-\mu_{t_k}^{\vec{z},\ell_j}+\Delta\mu_{t_k}^{\vec{z},\ell_j}\bigr)
\right).
$$
The first term is exogenous, with
$\E^{\Pbb}[\Sb_{t_k}^{\ell_j}]
=\theta^{\ell_j}+(s_0-\theta^{\ell_j})e^{-\kappa t_k}$.
Given $R_{t_k}^{L}$, let $a\in\{p,op\}$ denote the peak and off-peak regimes.
The variable $Q_{t_k}^{a}$ is the residual conventional production required
after renewable supply:
$$
Q_{t_k}^{a}=(D_{t_k}^{a}-R_{t_k}^{L})_+,
\qquad a\in\{p,op\}.
$$
The capped inverse baseline-supply rule is then imposed by
$$
U_{t_k}^{a}=F_0^{-1}(Q_{t_k}^{a}),\qquad
P_{t_k}^{a}=\min(U_{t_k}^{a},\overline P),
\qquad a\in\{p,op\}.
$$
Set
$$
\widehat P_{t_k}:=c_pP_{t_k}^{p}+c_{op}P_{t_k}^{op}.
$$
The coefficients $c_p$ and $c_{op}$ are the fractions of peak and off-peak hours in one week, so $\widehat P_{t_k}$ is the time-weighted average electricity price faced by a renewable producer.

The regulator objective used in the computation is obtained by discretizing the
ordered-stopping formulation in Theorem~\ref{thm:ordered_stopping}.
In the objective function, $\widehat P_{t_k}$ and $P_cf_c$
are expressed in million GBP per GW per year using the conversions in Section~\ref{sec:experiments}.
We use the convention $\mu_{t_k}^{\vec{z},\ell_L}=q_{k,\vec{z}}$ and
$\Delta\mu_{t_k}^{\vec{z},\ell_L}=0$.
The discrete analogue of the ordered stopping layers is then the
difference between adjacent post-decision waiting masses at the same node,
and the discretized objective is
\begin{align*}
\mathcal J_L
=& \sum_{k=0}^{n-1}e^{-\rho t_k}\lambda_CP_cf_c
\big(c_pQ_{t_k}^{p}+c_{op}Q_{t_k}^{op}\big)\Delta t \\
& + \sum_{j=0}^{L-1}\left(\sum_{q=0}^{j}w_q\right)
\sum_{k=0}^{n-1}\sum_{\vec{z}\in\Zc_k}e^{-\rho t_k}
\big(C_{t_k}-M\widehat P_{t_k}z_k^{\ell_j}\big)\\
& \quad \times\Big[(\mu_{t_k}^{\vec{z},\ell_{j+1}}-\Delta\mu_{t_k}^{\vec{z},\ell_{j+1}})
-(\mu_{t_k}^{\vec{z},\ell_j}-\Delta\mu_{t_k}^{\vec{z},\ell_j})\Big]\Delta t .
\end{align*}
The last layer uses
$q_{k,\vec{z}}-\mu_{t_k}^{\vec{z},\ell_{L-1}}+\Delta\mu_{t_k}^{\vec{z},\ell_{L-1}}$,
the probability that all types have entered at node $\vec{z}$.
In the continuous formulation of Theorem~\ref{thm:ordered_stopping}, the
subsidy term is integrated over the type variable. After discretization, this
type integral becomes a weighted sum. For the $j$-th ordered layer, the relevant
mass is the cumulative type weight $\sum_{q=0}^{j}w_q$.
We recover the common subsidy by backward conditional expectation under the
computed entry rule. We verify that the prescribed entry times are optimal
responses and that the expected payments agree with the subsidy term in
$\mathcal J_L$.

\textbf{Link with the model of Sections~\ref{sec:MFG}--\ref{sec:subsidy}.}
The numerical specification extends the model in three respects.
First, there is an existing renewable capacity $I$, whose expected output is exogenous and can be subtracted from each demand path.
Second, demand is split into peak and off-peak regimes with separate market-clearing prices, and producers are paid the time-weighted average price $\widehat P$.
Both regime prices are non-increasing and Lipschitz continuous in renewable supply, and so is $\widehat P$.
Third, the regulator values carbon at $\lambda_C P_c$ rather than at the market price $P_c$; this only rescales the carbon term in \eqref{eq:principal}, so $P_c$ in Section~\ref{sec:subsidy} should be read as the social carbon value.
Assumption~\ref{assum:wellposedness}.(iii) is not imposed regime by regime: the off-peak price does reach zero at some dates (see Figures~\ref{fig:l10-with-regulator} and~\ref{fig:l10-linear-policy}).
Since the producers' reward depends on prices only through $\widehat P$, what the theory needs is $\widehat P_{t_k} > 0$, which ensures that the reward is strictly monotone in the type; we check that this holds in all experiments.
Hence the ordered-stopping formulation remains applicable.

\textbf{Numerical solution.}
We apply the reformulation of \mbox{B{\"a}rmann} et al.~\cite[Table~1]{BaermannEtAl2023} to the bilinear terms and use
tangent and secant bounds on the resulting univariate quadratic terms to construct a mixed-integer linear programming (MILP) problem. We solve the resulting MILP using the solver Gurobi (https://www.gurobi.com).
We then substitute the computed probabilities $(\mu^*,\Delta\mu^*)$ into
the original objective $\mathcal J_L$, recomputing supply and prices
under the original market-clearing rule. 
Denoting the optimal value of the MILP by $\underline{\mathcal J}_L$, we compute the relative gap as
\begin{equation} \label{eq:relative_gap}
\frac{\mathcal J_L(\mu^*,\Delta\mu^*)-\underline{\mathcal J}_L}
     {\mathcal J_L(\mu^*,\Delta\mu^*)}.
\end{equation}

For comparison, we consider a deterministic linear subsidy $y(t)=b(1-t/T)$, with initial payment $b\geq 0$ and $y(T)=0$.
For each candidate $b$, the market equilibrium is recomputed under the discounted payment $Y_t=e^{-\rho t}y(t)$. 
We add the expected discounted subsidy payments
\[
\sum_{j=0}^{L-1}w_j\sum_{k=0}^{n-1}e^{-\rho t_k}y(t_k)
\sum_{\vec{z}\in\Zc_k}\Delta\mu_{t_k}^{\vec{z},\ell_j}
\]
to the discounted carbon cost at that equilibrium. Among the computed equilibria with deterministic initial entry, we select the value of $b$ that gives the lowest total cost.

\begin{table}[H]
\centering
\fbox{
\begin{minipage}{0.93\textwidth}
\vspace{.5\baselineskip}
\textbf{Algorithm:  Computing the optimal and approximated linear subsidies.}

\medskip
\noindent\textbf{Input:} Time grid $\{t_k\}$, joint state grids $\{\Zc_k\}$,
transition kernels $\{K_k\}$, initial node $\vec{z}_0$,  types $\{\ell_j\}$ with weights $\vec{w}$,
total capacities $I$ and $M$, demand and cost paths, carbon parameters, and candidate values of $b$.

\medskip
\noindent\textbf{Output:} Computed regulator solution
$(\mu^*,\Delta\mu^*)$, its total social cost, and the selected
initial payment $b$ for the linear subsidy.

\begin{enumerate}
\item  \textbf{Heuristic warm start. Use the earliest optimal entry times under
the no-subsidy equilibrium prices to initialize the regulator problem.}
\item  \textbf{Optimal subsidy. Solve the MILP relaxation.
Recompute supply and prices, recover the subsidy process $Y$, and evaluate $\mathcal J_L$.}
\item  \textbf{Linear subsidy. For each candidate $b$, find the
equilibrium under \mbox{$y(t)=b(1-t/T)$} and verify best responses.}
\item  \textbf{Selection.} Among candidates with deterministic entry
decisions at $t=0$, choose the one with the lowest total social cost.
\vspace{.5\baselineskip}
\end{enumerate}
\end{minipage}
}
\end{table}

\begin{remark}
One could also design a dynamic programming method based on the equivalent
formulation in Theorem~\ref{thm:regulator_equivalent}. However, after
discretization, the number of possible states and ordered stopping
configurations becomes very large. This leads to a heavy computational burden
and very long running time. For this reason, the numerical implementation in
this subsection uses the ordered-stopping discretization and constrained optimization
procedure described above.
\end{remark}

\subsection{Numerical experiments}
\label{sec:experiments}
The goal of this subsection is to provide a numerical illustration of the
mechanism developed in the paper. The experiment follows the calibration style
of the electricity-market illustrations in A\"id, Dumitrescu and Tankov
\cite{AidDT} and Dumitrescu, Leutscher and Tankov \cite{DLT2023}: the demand
process is based on long-term electricity-demand projections, and peak and
off-peak prices are computed separately. The objective here is not to produce a
literal forecast of the electricity market, but to show the economic mechanism
generated by the model.
Concretely, we will compare the equilibrium of the case without subsidies, the case with optimal subsidy and that with linear subsidy.

\subsubsection{Market calibration}

\begin{figure}[H]
\centering
\includegraphics[width=0.94\textwidth]{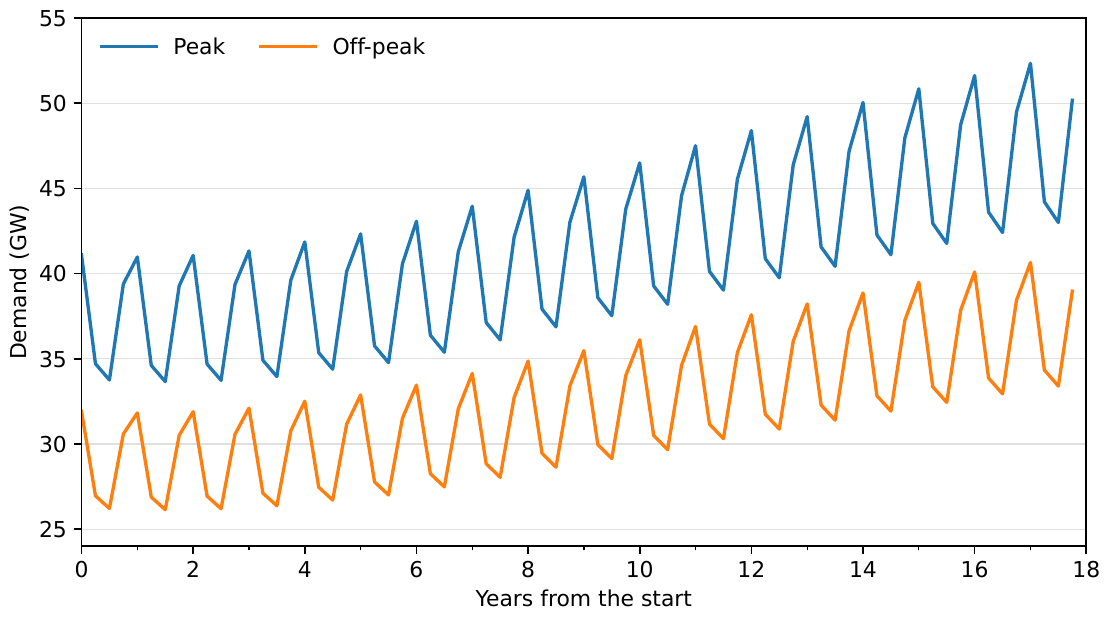}
\caption{Quarterly peak and off-peak electricity demand (GW),
based on the UK projections in \protect\cite{BEIS2019F} and the seasonal factors from the replication code for \protect\cite{DLT2023}.}
\label{fig:quarterly-demand}
\end{figure}

The time horizon is \(T=18\) years and the time step is quarterly,
\(\Delta t=0.25\).  The
discount rate is \( \rho=0.086 \) as in \cite{AidDT,DLT2023}. The peak and off-peak weights are
\[
c_p=\frac{65}{168}, \qquad c_{op}=\frac{103}{168},
\]
which correspond to peak hours from Monday to Friday, 7AM--8PM.  Figure~\ref{fig:quarterly-demand} shows quarterly peak and off-peak demand.
We use the demand inputs from the \href{https://github.com/marcosle15/LPFP-Common-noise}{replication code}
for \cite{DLT2023}. The annual series is based on projected UK final
electricity consumption for 2022--2039 (reference scenario, Annex~F
of \cite{BEIS2019F}). We convert annual demand from kilotonnes of oil
equivalent~(ktoe) to average power in GW using 11.63 GWh per ktoe
and 8,766 hours per year. We round to 0.01~GW.
We apply quarterly multipliers of $1.10352635$, $0.93209028$, $0.90656527$
and $1.05781809$ to these averages. The result is
$c_pD^p+c_{op}D^{op}$, with $D^p/D^{op}\simeq1.28756304$.

We follow the linear baseline-supply assumption used in the numerical
illustrations of \cite{AidDT}. In the present reduced-form market model,
baseline supply represents installed generation capacity that is not
strategically optimized in the renewable-entry problem, such as nuclear,
pumped-storage and flexible conventional generation. We set the effective
baseline installed generation scale to \(40\) GW and use
\[
F_0(p)=\frac{40}{150}p,\qquad \overline P=150.
\]
Thus baseline supply increases linearly from zero at zero price to \(40\) GW at
the price cap \(\overline P=150\).

The market carbon price is kept at
\[
P_c=78,
\]
while the regulator objective uses an environmental weight
\[
\lambda_C=\frac{300}{78}\simeq 3.8462.
\]
Thus the effective social cost of carbon in the regulator objective is
\(\lambda_CP_c=300\) per tonne of \(\mathrm{CO}_2\). The value \(300\) is used
as a policy-appraisal carbon value rather than as a market allowance price. This
choice is approximately consistent with the UK Government's central carbon value
for policy appraisal around 2035, which is reported as about \(302\)
GBP/tCO\(_2\)e in 2020 prices in the official greenhouse-gas valuation guidance
\cite{UKCarbonValues}.
We use the emission factor \(f_c=450\,\mathrm{gCO_2/kWh}\) for
residual conventional generation, taking gas-fired generation as the
emissions benchmark.
With output measured in GW, annual electricity revenue in million
GBP is the electricity price in GBP/MWh times output multiplied by
\(8.766\). Annual carbon cost in the same units is \(P_cf_c\) times
residual conventional output multiplied by \(0.008766\) (both conversions use 8,766 hours per year), before applying
\(\lambda_C\).

We use the aggregate capacity scales of \cite{AidDT,DLT2023}.
With $I=35.6$ GW, $M=47$ GW and ten equally weighted types, each
type contributes $3.56$ GW of installed capacity and up to $4.7$ GW
of new capacity.
For the renewable investment cost, we use a high-cost offshore-wind
calibration. We use an
assumed effective offshore-wind capital-cost coefficient of \(2460\) GBP/kW and a fixed
operation and maintenance coefficient of \(43.3\) GBP/kW/year. The latter
corresponds to the DESNZ offshore-wind fixed operation and maintenance
assumption of \(43300\) GBP/MW/year for 2025 commissioning in
Electricity Generation Costs 2023, Annex A \cite{DESNZ}. The model uses these
monetary calibration inputs directly at their quoted values.

\begin{table}[H]
\centering\small
\begin{tabularx}{\textwidth}{>{\raggedright\arraybackslash}p{0.24\textwidth} >{\raggedright\arraybackslash}p{0.25\textwidth} >{\raggedright\arraybackslash}X}
\toprule
Parameter & Value & Interpretation \\
\midrule
Horizon & \(T=18\) & years \\
Time step & \(\Delta t=0.25\) & quarterly grid \\
Discount rate & \(\rho=0.086\) & {\leavevmode\color{rev}  \cite{AidDT,DLT2023}} \\
Type grid & \(L=10\), \(w_j=1/10\) & ten representative producers \\
{  Potential capacity} & \(M=47\) & {  GW, total additional capacity} \\
{  Installed capacity} & \(I=35.6\) & { GW, total existing capacity} \\
Capacity-factor volatility & \(\delta=0.09\) & common across producer types \\
Initial capacity factor & \(s_0=0.4\) & initial vector \(\vec{z}_0=(s_0,\ldots,s_0)\) \\
Mean reversion & \(\kappa=0.5\) & common across producer types \\
State grid \(\Zc_k\) & \(30\) joint nodes & representative vectors \(\vec{z}\) at each positive grid date \\
Carbon price & \(P_c=78\) & market carbon price (GBP/tCO$_2$) \\
Environmental weight & \(\lambda_C=300/78\) & social carbon value adjustment \\
Emission factor & \(f_c=450\) & \(\mathrm{gCO_2/kWh}\) \\
Baseline supply & \(F_0(p)=40p/150\) & effective flexible baseline supply \\
Price cap & \(\overline P=150\) & market price cap (GBP/MWh) \\
Fixed cost & \(2460\times M\) & assumed offshore capital cost (million GBP) \\
Running cost & \(43.3\times M\) & DESNZ offshore fixed O\&M (million GBP/year) \\
Depreciation rate & \(\gamma_R=\log(2)/10\) & annual rate \\
\bottomrule
\end{tabularx}
\caption{Main numerical parameters.}
\label{tab:l10-main-parameters}
\end{table}
\subsubsection{Numerical results}

The ten types have equal weights $w_j=1/10$. They share the parameters in Table~\ref{tab:l10-main-parameters} and differ only in the mean capacity factors $\theta^{\ell_j}$ in Table~\ref{tab:l10-type-profile}.
For each profile we cluster the joint states from 15,000 paths at each positive date and estimate transitions using 4,096 draws per node.
We verify that the weighted average electricity price remains strictly positive in all numerical experiments, even under full entry.

\begin{table}[H]
\centering
\resizebox{\textwidth}{!}{%
\begin{tabular}{rrrrrrrrrr}
\toprule
\multicolumn{10}{c}{Components \(\theta^{\ell_j}\) of the mean vector \(\vec{\theta}\)} \\
\midrule
0.4260 & 0.4220 & 0.4180 & 0.4140 & 0.4100 & 0.4060 & 0.4020 & 0.3980 & 0.3940 & 0.3905 \\
\bottomrule
\end{tabular}
}
\caption{Type-dependent capacity-factor means used in the numerical experiment.}
\label{tab:l10-type-profile}
\end{table}

Table~\ref{tab:l10-cost-results} gives the discounted expected costs in million GBP. All reductions are relative to the equilibrium without subsidies.

\begin{table}[H]
\centering
\small
\begin{tabular}{@{}lrrrr@{}}
\toprule
Policy & Carbon cost & Subsidy & Total cost & Reduction \\
\midrule
No subsidy & 217,107.93 & 0.00 & 217,107.93 & --- \\
Optimal subsidy & 63,857.38 & 70,967.95 & 134,825.33 & 37.90\% \\
Linear subsidy & 57,016.09 & 78,865.60 & 135,881.69 & 37.41\% \\
\bottomrule
\end{tabular}
\caption{Discounted costs (million GBP) and reductions in total social cost.}
\label{tab:l10-cost-results}
\end{table}
Under optimal subsidy scheme, the carbon cost is reduced by $70.59\%$ and total cost by $37.90\%$. 
Its total cost is $134{,}825.33$ million GBP and the mixed-integer linear relaxation gives a lower bound of $134{,}816.45$ million GBP. The relative gap value in \eqref{eq:relative_gap} is $0.0066\%$.

We vary $b$ from $0$ to $120{,}000$ in steps of $5{,}000$, using a finer
step of $500$ between $85{,}000$ and $105{,}000$. For $r=6,\ldots,10$,
we also compute prices assuming that the first $r$ types enter immediately
and the rest wait until $T$. At these prices, we use bisection to find the payment that
makes type $\ell_{r-1}$ indifferent between immediate entry and waiting,
then round it up to a whole number (in million GBP).
Among the admissible candidates, $b=98{,}582$, obtained by this bisection step with $r=8$, yields the lowest total
social cost. Eight types enter immediately and two wait until $T$,
so total payments are $0.8b=78{,}865.60$ million GBP.
This rule reduces total social cost by $37.41\%$ relative to no subsidy.

\begin{figure}[H]
\centering
\includegraphics[width=0.92\textwidth]{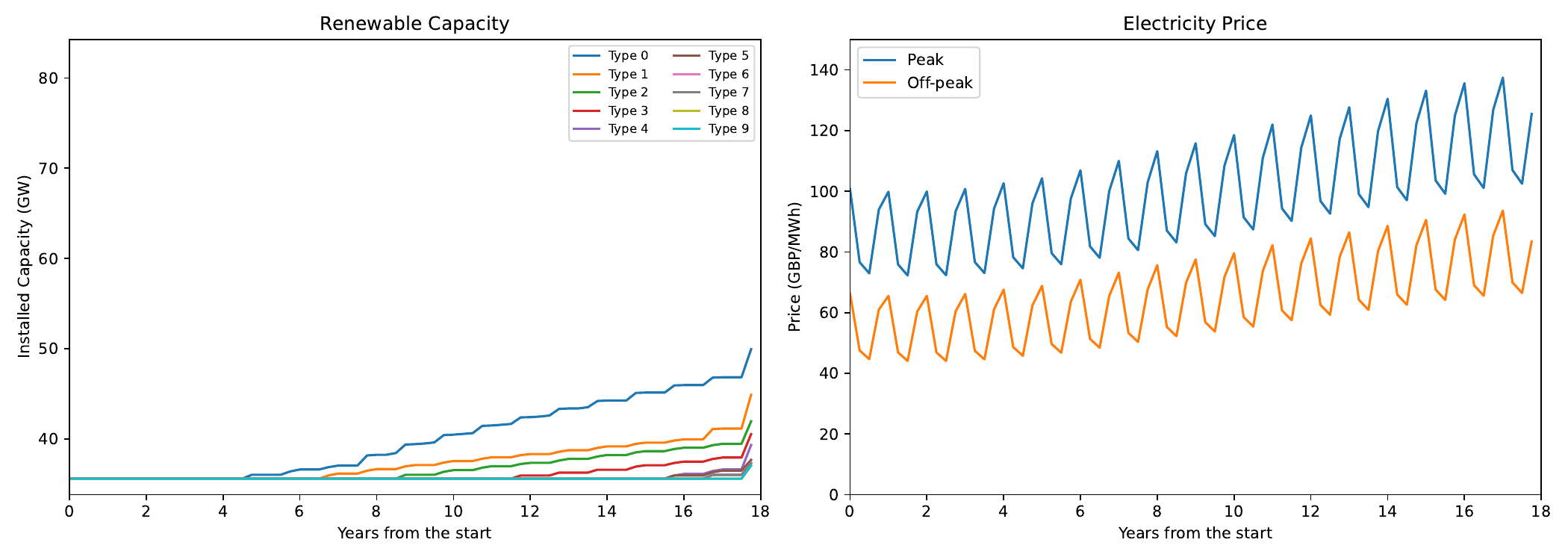}
\caption{Equilibrium without subsidy: renewable capacity and peak/off-peak electricity prices.}
\label{fig:l10-without-regulator}
\end{figure}

\begin{figure}[H]
\centering
\includegraphics[width=0.92\textwidth]{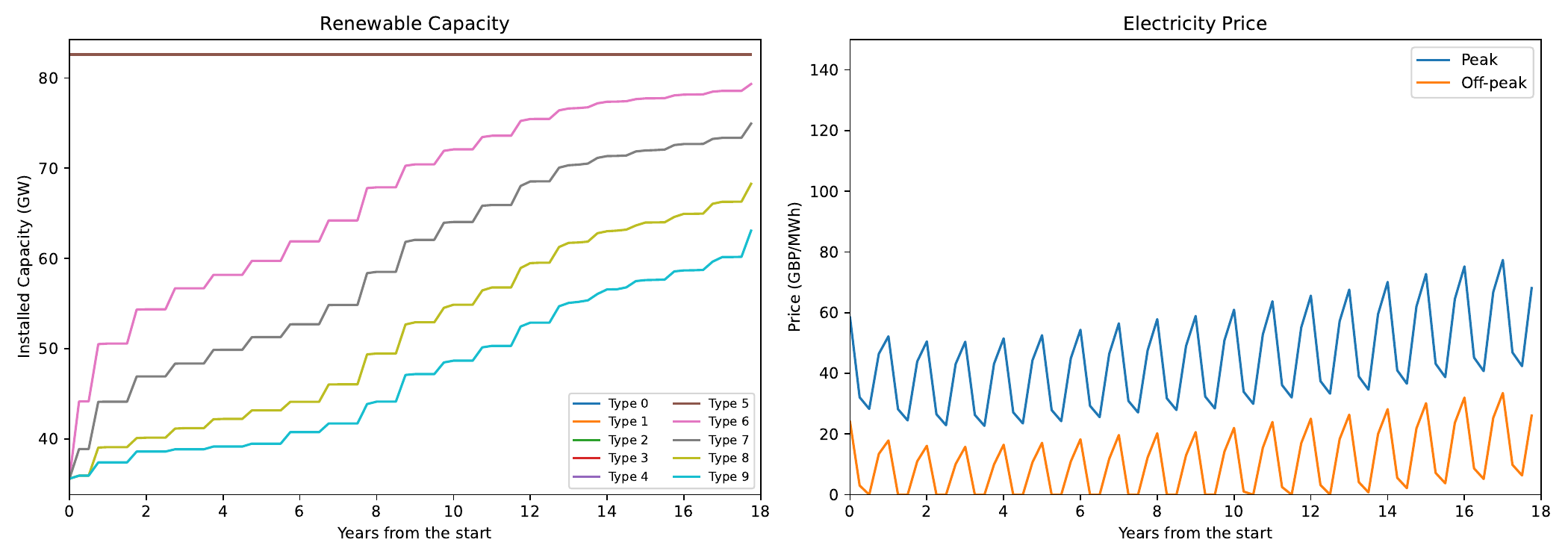}
\caption{Equilibrium under the optimal subsidy: renewable capacity and peak/off-peak electricity prices.}
\label{fig:l10-with-regulator}
\end{figure}

\begin{figure}[H]
\centering
\includegraphics[width=0.92\textwidth]{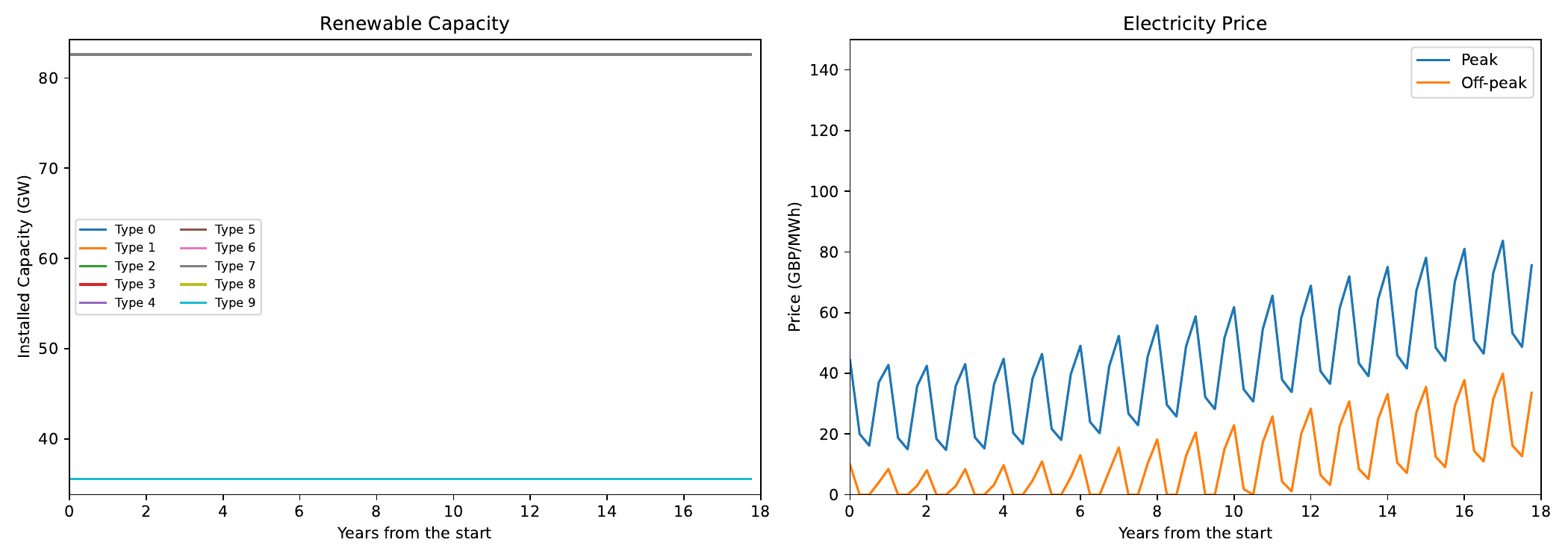}
\caption{Equilibrium under the linear subsidy $y(t)=98{,}582(1-t/18)$: renewable capacity and peak/off-peak electricity prices.}
\label{fig:l10-linear-policy}
\end{figure}

Figure~\ref{fig:l10-without-regulator} shows the equilibrium without subsidy, which plays the role of the baseline scenario. 
The capacity curves in Figures~\ref{fig:l10-without-regulator}--\ref{fig:l10-linear-policy} show $I+M\Pbb(\tau_{\ell_j}\le t_k)$ for each type. 
Their weighted average gives aggregate installed capacity. 
We plot the 72 production dates, omitting the terminal stop at $T$. In this case, several renewable types enter only gradually, so renewable penetration remains limited for a long part of the horizon. 
Consequently, a larger share of demand is met by conventional production, and both peak and off-peak prices stay relatively high.

Figure~\ref{fig:l10-with-regulator} reports the results under optimal subsidy.
Its transfer scheme brings forward renewable entry for a larger set of producer types, which is visible in the left panel through the faster increase in installed renewable capacity. Six classes enter at the initial date and their full-capacity curves coincide. 
In terms of electricity prices, the main effect is a reduction of both peak and off-peak prices, because higher renewable penetration lowers the residual conventional production needed to clear the market.
This is the channel behind the reduction in carbon externality cost reported in Table~\ref{tab:l10-cost-results}.

In Figure~\ref{fig:l10-linear-policy}, types $\ell_0$ to $\ell_7$
enter immediately, while $\ell_8$ and $\ell_9$ do not enter before $T$.
This explains the two horizontal lines at $82.6$ and $35.6$~GW.
Aggregate capacity stays at $73.2$~GW. In Figure~\ref{fig:l10-with-regulator},
capacity under the optimal subsidy starts at $63.8$~GW
and rises as more producers enter. The linear rule initially yields
higher renewable output and lower peak prices. From $t=9.75$ years
onwards, output is higher and peak prices are lower under the optimal subsidy.

\begin{figure}[H]
\centering
\includegraphics[width=0.86\textwidth]{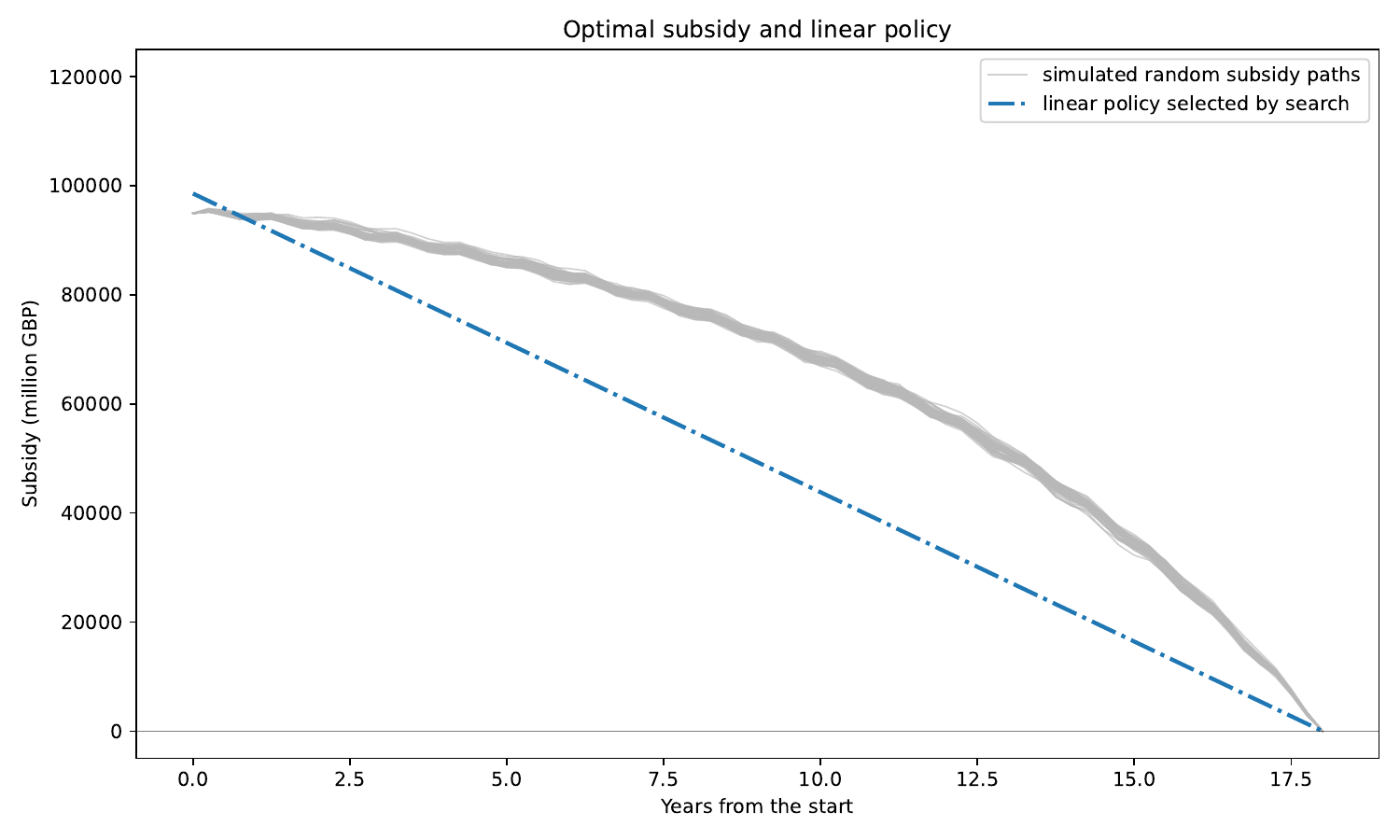}
\caption{Comparing the optimal subsidy and the linear subsidy.}
\label{fig:l10-subsidy-paths}
\end{figure}

Figure~\ref{fig:l10-subsidy-paths} shows that the linear subsidy starts
$3.8\%$ above the optimal subsidy but falls below all 40 simulated
paths by the end of the first year. It remains below them until both
subsidies reach zero at $T$. Yet the linear rule leads to higher total subsidy
payments because producers are paid only once, at entry. Eight types
receive the higher initial payment under the linear rule, whereas only
six enter immediately under the optimal subsidy. Table~\ref{tab:l10-cost-results}
shows that the additional subsidy payments slightly exceed the savings
in discounted carbon costs.

\appendix

\section{A law of large numbers for heterogeneous producers}
\label{app:LLN}

	In classical MFG, the agents are usually assumed to be homogeneous, so that the interaction term is obtained by the law of large numbers.
	We provide here an analogue of the law of large numbers in our heterogeneous setting to justify the interaction term in \eqref{eq:total_supply}.

	\begin{proposition} \label{prop:LLN}
		Let Assumptions \ref{assum:wellposedness} and \ref{assum:Y_M_l} hold true, and let $(\hat\tau_\ell)_{\ell \in [0,1]}$ be the Nash equilibrium constructed in Theorem \ref{thm:existence}.
		Suppose that $\big\{ (\ell^n_i)_{i=1, \cdots, n} ~: n \ge 1\big\}$ is a sequence of sets of pairwise distinct points in $[0,1]$ satisfying that 
		$$
			\gamma_n (d \ell) := \frac1n \sum_{i=1}^n \delta_{\ell^n_i} (d \ell) 
			~\longrightarrow~
			\gamma(d \ell)
			\mbox{weakly},
			~\mbox{as}~ n \longrightarrow \infty.
		$$
		Then, for each $t \in [0,T]$,
		\begin{align} \label{eq:total_supply_LLN}
		\lim_{n \to \infty}~
		\frac1n \sum_{i=1}^n S^{\ell^n_i}_t \1_{\{ t \ge \hat \tau_{\ell^n_i} \}}
		~=~
		\int_{0}^{1} \E\big[ S^{\ell}_t \1_{\{ t \ge \hat \tau_{\ell} \}} \big] ~\gamma(d \ell),~ \mbox{a.s.}
	\end{align}
	\end{proposition}
	\begin{proof}
	
	Fix $t \in [0,T]$ and let $g(\ell) := \E\big[ S^{\ell}_t \1_{\{ t \ge \hat \tau_{\ell} \}} \big]$, $\ell \in [0,1]$.

	\vspace{0.5em}

	\noindent $\mathrm{(i)}$ We first show that $g$ is continuous outside an at most countable set.
	Since $S^\ell$ is the strong solution of \eqref{eq:def_Sl} driven by $W^\ell$ and $\hat\tau_\ell = \taub_\ell(W^\ell)$,
	the pair $(S^\ell, \hat\tau_\ell)$ is the image of $W^\ell$ under the same measurable map as the pair $(\Sb^\ell, \taub_\ell)$ is of $\Wb$.
	Hence
	$$
		g(\ell) ~=~ \E^{\Pbb}\big[ \Sb^\ell_t \1_{\{ \taub_\ell \le t \}} \big].
	$$
	Note that all the processes $\Sb^\ell$ and all the stopping times $\taub_\ell$ are now defined on the same canonical space with the same Brownian motion $\Wb$.
	By Lemma \ref{lemm:increasing}, $\ell \longmapsto \Sb^\ell_t$ is continuous a.s.
	By \eqref{eq:taub_rep}, $\ell \longmapsto \taub_\ell$ is non-decreasing, so that $\ell \longmapsto \1_{\{\taub_\ell \le t\}}$ is non-increasing and,
	for each $\omb$, has at most one discontinuity, located at
	$$
		\ell^*(\omb) ~:=~ \sup\{ \ell \in [0,1] : \taub_\ell(\omb) \le t \}, \qquad \sup \varnothing := -\infty.
	$$
	Let $A := \{ \ell_0 \in [0,1] : \Pbb[\ell^* = \ell_0] > 0 \}$ be the set of atoms of the law of $\ell^*$, which is at most countable.
	For $\ell_0 \notin A$, we have $\1_{\{\taub_\ell \le t\}} \to \1_{\{\taub_{\ell_0} \le t\}}$ a.s.\ as $\ell \to \ell_0$,
	and, by dominated convergence (recall $0 \le \Sb^\ell_t \le 1$), $g(\ell) \to g(\ell_0)$.
	Thus $g$ is bounded and continuous on $[0,1] \setminus A$; since $\gamma$ has no atom, $\gamma(A) = 0$.

	\vspace{0.5em}

	\noindent $\mathrm{(ii)}$
	For each $n$ and $i = 1, \dots, n$, let
	$$
		X^n_i ~:=~  S^{\ell^n_i}_t \1_{\{ t \ge \hat \tau_{\ell^n_i} \}} - g(\ell^n_i),
		\qquad
		\overline X_n ~:=~ \frac1n \sum_{i=1}^n X^n_i,
		\qquad
		E_n ~:=~ \frac1n \sum_{i=1}^n g(\ell^n_i) ~=~ \int_0^1 g \, d\gamma_n,
	$$
	so that $\frac1n \sum_{i=1}^n S^{\ell^n_i}_t \1_{\{ t \ge \hat \tau_{\ell^n_i} \}} = \overline X_n + E_n$.
	Since the points $\ell^n_1, \dots, \ell^n_n$ are pairwise distinct and $X^n_i$ is a functional of $W^{\ell^n_i}$,
	the random variables $X^n_1, \dots, X^n_n$ are independent, centered and bounded by $1$.
	Expanding the fourth power and using independence, only the terms $\E[(X^n_i)^4]$ and $\E[(X^n_i)^2]\E[(X^n_j)^2]$, $i \neq j$, survive, so that
	$$
		\E \big[ \big( \overline X_n \big)^4 \big] ~\le~ \frac{n + 3n(n-1)}{n^4} ~\le~ \frac{3}{n^2}, ~\mbox{for all}~ n \ge 1.
	$$
	Hence $\E \big[ \sum_{n \ge 1} ( \overline X_n )^4 \big] <  \infty$, so that $\overline X_n \to 0$ a.s.
	(No independence across different $n$ is needed.)

	\vspace{0.5em}

	\noindent $\mathrm{(iii)}$
	Since $g$ is bounded, Borel and continuous $\gamma$-a.e.\ by (i), the weak convergence $\gamma_n \to \gamma$ implies
	$E_n = \int_0^1 g \, d\gamma_n \to \int_0^1 g \, d\gamma$.
	Combining with (ii), we obtain \eqref{eq:total_supply_LLN}.

	\end{proof}

\bibliographystyle{siam}
\bibliography{references}

\end{document}